\documentclass[11pt]{amsart}
\usepackage[T1]{fontenc}
\usepackage{lmodern}
\usepackage{amsmath,amssymb,amsthm,mathtools}
\usepackage[margin=1.05in]{geometry}
\usepackage{microtype}
\usepackage{enumitem}
\usepackage{hyperref}
\hypersetup{colorlinks=true,linkcolor=blue,citecolor=blue,urlcolor=blue,
  pdftitle={Stable wildness and tame quotients of free metabelian Lie algebras},
  pdfauthor={}}
\numberwithin{equation}{section}
\newtheorem{theorem}{Theorem}[section]
\newtheorem{lemma}[theorem]{Lemma}
\newtheorem{proposition}[theorem]{Proposition}
\newtheorem{corollary}[theorem]{Corollary}
\theoremstyle{definition}

\newtheorem{example}[theorem]{Example}
\theoremstyle{remark}
\newtheorem{remark}[theorem]{Remark}
\DeclareMathOperator{\Aut}{Aut}
\DeclareMathOperator{\IAut}{IAut}
\DeclareMathOperator{\TAut}{TAut}
\DeclareMathOperator{\GL}{GL}
\DeclareMathOperator{\SL}{SL}
\DeclareMathOperator{\Mat}{Mat}
\DeclareMathOperator{\End}{End}
\DeclareMathOperator{\tr}{tr}
\DeclareMathOperator{\id}{id}
\DeclareMathOperator{\Lie}{Lie}
\newcommand{\A}{\mathcal A}
\newcommand{\fg}{\mathfrak g}
\newcommand{\fa}{\mathfrak a}
\newcommand{\cH}{\mathcal H}
\setlist[enumerate]{label=\textup{(\roman*)},leftmargin=2.2em}
\setlist[itemize]{leftmargin=2.2em}
\allowdisplaybreaks[2]

\title[Stable wildness and tame quotients]{Stable wildness and tame quotients\\
of free metabelian Lie algebras}
\author{Alexei G. Miasnikov$\dag$ and Ivan P. Shestakov$\ddag$}
\address{Department of Mathematical Sciences, Stevens Institute of Technology,
Hoboken, New Jersey, USA}
\email{ amiasnikov@gmail.com} 
\address{Shenzhen International Center for Mathematics, Shenzhen, China}
\address{Instituto de Matem\'{a}tica e Estat\'{i}stica, Universidade de S\~{a}o Paulo, Brazil }
\email{ ivan.shestakov@gmail.com}

\thanks{${}^{\dag}$ Supported by the Nebius Academy research grant: AI in Math and Math Education}
\thanks{${}^{\ddag}$ Supported by  IMC SUSTech, Shenzhen, China, and by the grants CNPq  305196/2024-3  and FAPESP 2024/14914-9, Brazil}

\date{November 19, 2026}

\begin{document}
\begin{abstract}
Let \(M_n\) be the free metabelian Lie algebra of finite rank \(n\) over a
field \(F\), and let \(V=M_n/M_n'\). To every IA automorphism
\(\varphi\) of \(M_n\) we attach an element
\(\omega(\varphi)\in\Lambda_F^2V\): the trace of a relative \(K_1\)
class of a noncommutative Fox Jacobian whose coefficient algebra has
square-zero commutator ideal. Relative classes survive in absolute
\(K_1\) by polynomial homotopy invariance of \(K_2\). The map
\(\omega\) is a \(\GL(V)\)-equivariant homomorphism, vanishes on tame
automorphisms, and is compatible with adjoining free generators.
Consequently the cubic Chein automorphism \(w\mapsto w+[[t,z],w]\),
fixing the other free generators, is stably wild for every \(n\geq3\),
and so are the four-variable Lie analogue of Anick's automorphism and
Umirbaev's exceptional automorphism
\(x_i\mapsto x_i+[[x_1,x_2],x_i]\) \((i=1,2)\). An exponential
automorphism \(\exp(\operatorname{ad}m)\) has invariant
\(-(n-1)m_2\), where \(m_2\) is the quadratic component of \(m\). For
\(n\geq5\), explicit finite commutator identities together with
Umirbaev's generation theorem show that \(\omega\) identifies the
quotient of IA automorphisms by tame IA automorphisms with
\((\Lambda_F^2V,+)\); in particular, \(\exp(\operatorname{ad}m)\) is
then tame exactly when \((n-1)m_2=0\). In every rank, an automorphism is
stably tame if and only if \(\omega\) vanishes on its IA part; for
\(n\geq5\) every primitive element of \(M_n\) is tame, whereas some
primitive systems of \(n-1\) elements are not. For free Lie algebras and
free metabelian groups the analogous invariants vanish identically, and
\(\omega\) obstructs lifting automorphisms of \(M_n\) already to the free
solvable Lie algebra of derived length three; for \(n\geq5\), an
automorphism of \(M_n\) lifts to that algebra if and only if it is tame.
Finally, for \(n\geq4\) we
approximate the cubic
Chein automorphism to every finite degree by words of eight elementary
automorphisms, all fixing \(t\) and \(z\). All results hold over
arbitrary fields.
\end{abstract}
\maketitle

\section{Introduction}
\label{sec:introduction}

We prove that free metabelian Lie algebras of finite rank at least three
admit stably wild automorphisms over every field. For rank at least five,
we also determine the quotient of the IA automorphism group by its tame
subgroup: it is the additive exterior square of the abelianization, with
its natural general linear group action. Here IA automorphisms are those
acting trivially on the abelianization. These results answer the cubic
Chein tameness question, and the metabelian Lie analogue of Anick's
automorphism gives a further automorphism that remains wild after every
finite stabilization. All of them come from a single invariant
\(\omega\), constructed in Section~\ref{sec:fox-trace}.

Let \(F\) be a field and let \(L_n=L_F(x_1,\ldots,x_n)\) be the free
Lie algebra on \(n\) generators. For a Lie algebra \(L\) we write
\(L'=[L,L]\) for its derived algebra and \(L''=[L',L']\). We study the
automorphism group of the free metabelian Lie algebra
\[
 M_n=L_n/L_n''.
\]
We denote the images of the \(x_i\) in \(M_n\) again by \(x_i\), and for
named generators we write \(M_F(x,y,z,t)\), or \(M(x,y,z,t)\), for the free
metabelian Lie algebra on them. The algebra \(M_n\) is graded by degree in
the generators; \((M_n)_d\) denotes its homogeneous component of degree
\(d\), and \(M_n'=\bigoplus_{d\geq2}(M_n)_d\). All Lie brackets are
alternating, including in characteristic two, and all automorphisms are
\(F\)-linear. An elementary automorphism has
the form
\[
 x_k\longmapsto \alpha x_k+
 f(x_1,\ldots,\widehat{x_k},\ldots,x_n),\qquad
 x_j\longmapsto x_j\quad(j\ne k),
\]
where \(\alpha\in F^\times\). The subgroup generated by elementary
automorphisms is denoted by \(\TAut(M_n)\); its elements are called
\emph{tame}. An automorphism is \emph{wild} if it is not tame.
It is \emph{stably tame} if its extension fixing finitely many additional
free generators is tame, and \emph{stably wild} if every such finite
extension is wild.

A \emph{Chein automorphism}, or one-row transformation, fixes all but
at most one free generator. Elementary automorphisms are included,
but the changed image may also involve the changed generator.
A basic non-elementary example, for distinct free generators \(t,z,w\), is
\begin{equation}
\label{eq:cubic-chein}
 \chi(w)=w+[[t,z],w],\qquad
 \chi(u)=u\quad(u\ne w).
\end{equation}

The tameness question goes back to group theory. In 1965 Bachmuth
proved that every automorphism of the free metabelian group of rank two
is induced by an automorphism of the free group, and he noted that the
question in higher rank was open and ``exceedingly difficult to
decide''~\cite{Bachmuth65}. Chein answered it negatively in rank three
in 1968~\cite{Chein}, and in 1982 Bachmuth and Mochizuki showed that the
automorphism group of the free metabelian group of rank three is not even
finitely generated~\cite{BachmuthMochizuki82}. In rank at least four the
answer is positive: by theorems of Bachmuth and
Mochizuki~\cite{BachmuthMochizuki85} and of Roman'kov~\cite{Romankov85}
from 1985, every automorphism of a free metabelian group of rank at least
four is tame; the proof of Bachmuth and Mochizuki relies on results of
Suslin~\cite{Suslin}. For free Lie algebras of finite rank over a field,
Cohn proved in 1964 that every automorphism is tame~\cite{Cohn64}. For
free metabelian Lie algebras, Bryant and Drensky raised explicitly the question of whether every automorphism of
\(M_n\) is tame, noting that the analogous question for groups had been
answered completely~\cite{BryantDrensky}. In small ranks the answer is
negative. Tame automorphisms of \(M_2\) are linear, so every nontrivial
exponential automorphism \(\exp(\operatorname{ad}m)=\id+\operatorname{ad}m\),
\(m\in M_2'\), of \(M_2\) is wild
(see~\cite[Proposition~4]{Shmelkin}), and in 1992 Drensky proved that
\(\exp(\operatorname{ad}[x_1,x_2])\) is wild in \(M_3\)~\cite{Drensky92}.
In characteristic zero, Bryant and Drensky showed in 1993 that the tame
automorphisms are dense in \(\Aut(M_n)\) for the formal power-series
topology when \(n\geq4\), but not when \(n=2,3\)~\cite{BryantDrensky}. Kofinas and Papistas gave more detailed
versions of these density results~\cite{KofinasPapistas16} and extended them
to free centre-by-metabelian~\cite{KofinasPapistas15} and
nilpotent-by-abelian~\cite{KofinasPapistas22} Lie algebras; in the free
(nilpotent of class two)-by-abelian Lie algebra of rank \(n\geq4\) they found
infinitely many non-tame automorphisms that induce the identity on
\(M_n\)~\cite[Proposition~4.1]{KofinasPapistas22}. In 2008 Roman'kov proved that
\(\Aut(M_3)\) is not finitely generated modulo the subgroup generated by
the tame and exponential automorphisms~\cite{Romankov08}. Claims of wild
automorphisms in ranks \(n\geq4\), by Bahturin and
Nabiyev~\cite{BahturinNabiyev} in 1992 and by \"Ozkurt and
Ekici~\cite{OzkurtEkici} in 2008, were shown in 2024 to contain fatal
errors~\cite{UmirbaevErroneous}, so the problem remained open for every
\(n\geq4\).

Umirbaev then reduced the problem to a single automorphism. He proved
that Chein automorphisms all of whose nonlinear terms
have degree at least four are tame when \(n\geq4\) and
\(\operatorname{char}F\ne3\), and when \(n\geq5\) over every
field~\cite[Theorem~1]{UmirbaevI}. His subsequent generation theorem
says that every automorphism of \(M_n\), for \(n\geq4\), is a product of
Chein automorphisms~\cite[Theorem~1]{UmirbaevII}. More precisely, for
\(n\geq5\) over every field, \(\Aut(M_n)\) is generated by linear
automorphisms, the quadratic elementary map \(x_1\mapsto x_1+[x_2,x_3]\),
and the cubic map \eqref{eq:cubic-chein}~\cite[Corollary~4]{UmirbaevII};
the same holds for \(n=4\) when
\(\operatorname{char}F\ne3\)~\cite[Theorem~2]{UmirbaevII}.
As recorded in~\cite[p.~2]{UmirbaevII}, Nauryzbaev had established
wildness of \eqref{eq:cubic-chein} in rank three. Its tameness in ranks
at least four is posed explicitly in~\cite[Problem~1]{UmirbaevII}. Our
first result gives a negative answer and includes all finite
stabilizations.

\begin{theorem}
\label{thm:chein}
Let \(F\) be any field and \(n\geq3\). The cubic Chein automorphism
\eqref{eq:cubic-chein} of \(M_n\) is stably wild.
\end{theorem}

Let
\[
 V=M_n/M_n',\qquad
 \IAut(M_n)=
 \ker\bigl(\Aut(M_n)\longrightarrow\GL(V)\bigr),
 \qquad
 \mathcal T_n=\IAut(M_n)\cap\TAut(M_n).
\]
We identify \(V\) with the span \((M_n)_1\) of the given free generators.
Since \(M_n\) is free on every basis of \(V\), each linear map
\(V\to M_n\) extends uniquely to an endomorphism of \(M_n\); in particular
\(\GL(V)\) is identified with the group of linear automorphisms, those
mapping \(V\) onto itself. For \(\alpha\in\Aut(M_n)\) let
\(\alpha_{\mathrm{lin}}\in\GL(V)\) be the map induced on \(V\). Then
\(\alpha=\eta\,\alpha_{\mathrm{lin}}\) with
\(\eta=\alpha\,\alpha_{\mathrm{lin}}^{-1}\in\IAut(M_n)\), and we call
\(\eta\) the \emph{IA part} of \(\alpha\). For \(g\in\GL(V)\), the
automorphism \(g\varphi g^{-1}\) is a \emph{linear conjugate} of
\(\varphi\). Our second result also uses Umirbaev's generation
theorem.

\begin{theorem}
\label{thm:quotient}
Let \(F\) be any field and \(n\geq5\).
Then \(\mathcal T_n\) is normal in \(\Aut(M_n)\), and there is a
canonical \(\GL(V)\)-equivariant isomorphism of additive groups
\[
 \IAut(M_n)/\mathcal T_n\cong(\Lambda_F^2V,+).
\]
The isomorphism is induced by the invariant \(\omega\) introduced below,
and it sends the class of the automorphism \(w\mapsto w+[[a,b],w]\), where
\(a,b,w\) are distinct members of a basis of \(V\) and the other members of
that basis are fixed, to \(-a\wedge b\).
Moreover,
\[
 \Aut(M_n)/\mathcal T_n
 \cong(\Lambda_F^2V,+)\rtimes\GL(V),
\]
where \(\GL(V)\) acts by its exterior-square representation.
\end{theorem}

A further application is the metabelian Lie analogue of Anick's
automorphism. On \(M_4=M_F(x,y,z,t)\), put
\begin{equation}
\label{eq:lie-anick}
 h=[t,x]-[y,z],\qquad
 \Phi=(x+[h,z],\,y+[t,h],\,z,t).
\end{equation}
Here a tuple lists the images of the free generators in the displayed
order.

\begin{theorem}
\label{thm:lie-anick}
Over every field, the automorphism \(\Phi\) in
\eqref{eq:lie-anick} is stably wild.
\end{theorem}

The commutative Anick automorphism
\[
 f_{\mathrm{com}}=
 \bigl(x+(tx-yz)z,\ y+t(tx-yz),\ z,\ t\bigr)
\]
of \(F[x,y,z,t]\) is tame when \(\operatorname{char}F\ne2\).
Miasnikov and Shestakov~\cite{MiasnikovShestakov} give an explicit
factorization which, after a linear change of coordinates, consists of
sixteen elementary automorphisms. Their construction splits a
determinant-dependent row operation into two commuting maps and uses
coordinates already present in the algebra as auxiliary variables in
commutator identities. The polynomial identities are defined over
\(\mathbb Z[1/2]\), and no additional variable is introduced.
By Theorem~\ref{thm:lie-anick}, the corresponding metabelian Lie
automorphism is stably wild over every field.

All wildness statements in this paper concern metabelian Lie algebras.
They do not settle the tameness of the associative automorphism of
\(F\langle x,y,z,t\rangle\) defined by the same generator images as
\(f_{\mathrm{com}}\).

By contrast, \(\Phi\) composed with the cubic Chein map
\(x\mapsto x+[[t,z],x]\) becomes tame after adjoining one free generator
(Remark~\ref{rem:anick-tame}). The Jacobian of \(\Phi\) is a
noncommutative lift of Cohn's classical matrix in \(\SL_2(F[x,y])\) that
is not a product of elementary matrices (Remark~\ref{rem:cohn}).

\subsection*{Method}
The coefficient algebra of our Fox calculus is
\begin{equation}
\label{eq:coefficient-intro}
 \A_n=
 F\langle U_1,\ldots,U_n\rangle/
 \bigl(U_i[U_j,U_k]:1\leq i,j,k\leq n\bigr).
\end{equation}
Let \(\Delta\) be its augmentation ideal, the kernel of the homomorphism
to \(F\) that sends every \(U_i\) to \(0\), and let \(I\) be its commutator
ideal, generated by the commutators \([U_i,U_j]\). Then \(\Delta I=0\) and
\(I^2=0\), and \(\A_n/I\cong F[u_1,\ldots,u_n]\), where \(u_i\) is the
image of \(U_i\) (Section~\ref{sec:coefficient}). Hence \(\A_n\), with the
bracket \(ab-ba\), is a metabelian Lie algebra, and \(M_n\) has a
noncommutative Fox derivative with values in the right \(\A_n\)-module
\(\A_n^n\) (Section~\ref{sec:fox}). Its Jacobian obeys a chain rule twisted by
ring automorphisms of \(\A_n\), and the Jacobian of a tame automorphism
has the \(K_1\)-class of a scalar matrix. For an IA automorphism
\(\varphi\), the class \([J(\varphi)]\in K_1(\A_n)\) lifts uniquely to
the relative group \(K_1(\A_n,I)\) of Section~\ref{sec:k-theory};
uniqueness comes from
\(K_2(F)\cong K_2(F[u_1,\ldots,u_n])\). The trace of the lift lies in
\(I/[\A_n,I]\cong\Lambda_F^2V\), where \([\A_n,I]\) is the additive span
of the elements \(ac-ca\) with \(a\in\A_n\) and \(c\in I\), and we denote
it by \(\omega(\varphi)\). In fact \(K_1(\A_n)\cong F^\times\times\Lambda_F^2V\)
(Proposition~\ref{prop:k1-coefficient}), so the determinant of the linear
part and \(\omega\) are all the information the Jacobian class carries.

By Theorem~\ref{thm:omega}, \(\omega\) is a \(\GL(V)\)-equivariant
homomorphism on \(\IAut(M_n)\), vanishes on \(\mathcal T_n\), and is
compatible with adjoining free generators. Theorems~\ref{thm:chein}
and~\ref{thm:lie-anick} therefore reduce to the computations
\(\omega(\chi)=-t\wedge z\) and \(\omega(\Phi)=t\wedge z\), and
Corollary~\ref{cor:exponential} to the formula
\(\omega(\exp(\operatorname{ad}m))=-(n-1)m_2\)
(Proposition~\ref{prop:exponential}). For a Chein automorphism,
\(\omega\) is read off from a single entry of the Jacobian
(Lemma~\ref{lem:chein-formula}). For Theorem~\ref{thm:quotient},
explicit finite commutator identities show that the linear conjugates of
\(\chi\) normalize \(\mathcal T_n\) and commute modulo \(\mathcal T_n\).
The invariant \(\omega\) identifies the group they generate, modulo
\(\mathcal T_n\), with \(\Lambda_F^2V\), and Umirbaev's generation
theorem shows that this group is all of \(\IAut(M_n)\).

\subsection*{Search for invariants}
The usual Fox calculus for \(M_n\) has coefficients in
\(F[u_1,\ldots,u_n]\), and it cannot see \(\chi\). Modulo \(I\), the
\(w\)-column of the Fox Jacobian \(J(\chi)\) of Section~\ref{sec:fox} is \(e_w+(e_tu_z-e_zu_t)u_w\), so the
commutative Jacobian of \(\chi\) is a product of two elementary
matrices, exactly as for an elementary automorphism. More generally, for
\(n\geq3\) the commutative Jacobian of every IA automorphism is a
product of elementary matrices, by Suslin's theorem
(Remark~\ref{rem:commutative}). What distinguishes \(\chi\) from an
elementary map is that its increment \([[t,z],w]\) involves \(w\), with
the commutator \([t,z]\) as coefficient, and commutative coefficients
kill that coefficient. The relations of \(\A_n\) are chosen so that the
Fox calculus of \(L_n\), which takes values in the free associative
algebra, descends to \(M_n\) while retaining this first-order
commutator: in \(\A_n\), the \(w\)-th diagonal entry of \(J(\chi)\) is
\(1-[T,Z]\).

For matrices \(X,Y\) over the square-zero ideal \(I\) we have
\({(1+X)(1+Y)=1+X+Y}\), so the natural invariant of such units is the
trace, with values in \(I/[\A_n,I]\cong\Lambda_F^2V\); it sends
\(1-[T,Z]\) to \(-t\wedge z\). This target is the expected one. By
Umirbaev's generation theorem, for \(n\geq5\) an obstruction can only be
carried by the cubic maps of Section~\ref{sec:tame-quotient}, which are
labelled by an element \([a,b]\) of \(\Lambda_F^2V\) and a target that
tame maps can move (Lemma~\ref{lem:cubic-target-transfer}).

The decisive point is that this trace survives in absolute \(K_1\), and
here Lie algebras differ from groups (Section~\ref{sec:groups} makes this
precise). In a free metabelian group, the
analogue of \(\chi\) is \(w\mapsto cwc^{-1}\) with
\(c=tzt^{-1}z^{-1}\). It is tame: it is a product of conjugations by
\(t^{\pm1}\) and \(z^{\pm1}\), each a product of two elementary
automorphisms. Its Fox derivative with respect to \(w\) is \(c\) itself,
a commutator of the units \(t\) and \(z\) of the group ring; its class is
the boundary of the Steinberg symbol \(\{t,z\}\), and it vanishes in
\(K_1\). In \(\A_n\), modulo terms of degree three, \(1-[T,Z]\) is still
the commutator \((1+Z)(1+T)(1+Z)^{-1}(1+T)^{-1}\). But \(1+T\) and
\(1+Z\) are not invertible in \(\A_n\), and since
\(K_2(F[u_1,\ldots,u_n])=K_2(F)\) consists of constant classes, nothing
in \(K_2\) can kill \(1-[T,Z]\) (Lemma~\ref{lem:trace-injection}). In
completions these units exist and the class dies. Accordingly, \(\chi\)
has tame approximations of every degree
(Theorem~\ref{thm:approximation}), and \(\omega\) is invisible to finite
truncations (Section~\ref{sec:truncations}).

Unlike the earlier claims of wildness recalled above, the argument here
rests on the noncommutative coefficients and on the \(K_2\) argument;
these are what make \(\omega\) nontrivial.

\subsection*{Earlier Jacobian invariants}
Invariants read off from Fox Jacobians have been used before to detect
non-tame automorphisms. Bryant, Gupta, Levin and Mochizuki~\cite{BGLM}
gave a trace condition, in terms of Fox derivatives, for tameness of
central automorphisms of free nilpotent groups, and Bryant and
Drensky~\cite{BryantDrenskyLift} adapted it to algebras: if an
automorphism of a free associative or free Lie algebra differs from the
identity from degree~\(k\) on, the
degree-\((k-1)\) part of the trace of its Fox Jacobian is cyclically
equivalent to zero, that is, a linear combination of differences
\(w-w'\) of words that are cyclic permutations of each other. Drensky and Yu used this test to find a wild
automorphism of a free metabelian associative algebra~\cite{DrenskyYu}, and
Liu~\cite{Liu14} extended it to the two-sided Jacobian of Dicks and
Lewin~\cite{DicksLewin}. Morita's traces, defined through the Magnus representation, obstruct
the surjectivity of the Johnson homomorphisms~\cite{Morita93}, and Satoh
used them to determine the Johnson cokernels for free metabelian
groups~\cite{Satoh09}. Lustig~\cite{Lustig91} and Lustig and
Moriah~\cite{LustigMoriah} distinguished Nielsen classes of generating
systems by Whitehead-group and torsion invariants built from Fox
derivatives, and Shpilrain~\cite{Shpilrain97} detected non-tame
automorphisms of relatively free groups by Dieudonn\'e-type determinants
over quotients of group rings. Cohn's work on
\(\mathrm{GE}_2\), the subgroup of \(\GL_2\) generated by elementary and
invertible diagonal matrices~\cite{Cohn66}, enters the wildness proofs
of~\cite{DrenskyYu,UmirbaevAnick}; the divergence of Shestakov and
Umirbaev~\cite{ShestakovUmirbaev} detects absolutely wild automorphisms
(Remark~\ref{rem:absolute}); and for polynomial automorphisms over a
ring, a Jacobian determinant outside the base ring precludes stable
tameness~\cite{BersonEssenWright}.

The invariant \(\omega\) differs in that it is a trace modulo
\([\A_n,I]\) only. For \(x\in I\) we have \(xU_k=-[U_k,x]\), because
\(\Delta I=0\); hence \(I/[\A_n,I]\) is spanned by the classes of the
\(C_{ij}\), and every element of \(I\) is a sum of commutators in
\(\A_n\). Reducing modulo all commutators, as the trace test and the
divergence do, therefore discards the group in which \(\omega\) takes its
values; for instance, the trace \(-[T,Z]\) of \(J(\chi)-1\) has zero
cyclic class. Truncations lose \(\omega\) as well
(Section~\ref{sec:truncations}); the \(\mathrm{GE}_2\) criteria concern
\(2\times2\) matrices over polynomial rings, whose obstruction disappears
after stabilization by Suslin's theorem~\cite{Suslin}; and on the group
side the analogue of \(\omega\) vanishes for free metabelian groups
(Section~\ref{sec:groups}).

\subsection*{Approximations}
In ranks at least four, the cubic Chein automorphism \(\chi\)
nevertheless admits remarkably short tame approximations: a word of
eight elementary automorphisms matches it to any prescribed finite
degree. Two endomorphisms of \(M_n\) agree \emph{through degree \(N\)} if the differences of
their generator images lie in \(\bigoplus_{d>N}(M_n)_d\).

\begin{theorem}
\label{thm:approximation}
Let \(F\) be any field and let \(n\geq4\). For every integer \(m\geq1\)
there is a tame IA automorphism \(\theta_m\), given by a word of eight
elementary factors, which agrees with \(\chi\) through degree \(2m+1\).
Every factor fixes \(t,z\) and every generator outside \(\{t,z,w,x\}\).
\end{theorem}

In characteristic zero, Bryant and Drensky proved that the tame
automorphism group of \(M_n\), for \(n\geq4\), is dense in the formal
power-series topology~\cite[Theorem~3.11]{BryantDrensky}.
Theorem~\ref{thm:approximation} gives a uniform eight-factor formula for
the particular cubic map over every field, and the bound \(2m+1\) is
sharp for these words (Remark~\ref{rem:sharp}). Since \(\theta_m\) is
tame, \(\omega(\theta_m)=0\ne\omega(\chi)\): the invariant is not
determined by any finite truncation, because it uses the full,
untruncated coefficient algebra (Section~\ref{sec:truncations}). Shestakov and
Umirbaev~\cite{ShestakovUmirbaev} call an automorphism \emph{approximately
tame} if it agrees through every finite degree with some tame automorphism,
and \emph{absolutely wild} otherwise. Thus \(\chi\) is approximately tame
but stably wild, and stable wildness and absolute wildness are independent
notions (Remark~\ref{rem:absolute}).

\subsection*{Exponential automorphisms}
The same invariant settles two families studied by Umirbaev. For
\(m\in M_n'\), the derivation \(\operatorname{ad}m:u\mapsto[m,u]\)
satisfies \((\operatorname{ad}m)^2=0\), and
\(\exp(\operatorname{ad}m)=\id+\operatorname{ad}m\) is an IA
automorphism. The \emph{exceptional automorphism}
\begin{equation}
\label{eq:exceptional}
 \xi=\bigl(x_1+[[x_1,x_2],x_1],\ x_2+[[x_1,x_2],x_2],\ x_3,\ldots,x_n\bigr)
\end{equation}
is the extension of \(\exp(\operatorname{ad}[x_1,x_2])\) from \(M_2\)
to \(M_n\) fixing \(x_3,\ldots,x_n\); Umirbaev proved that it is a
product of Chein automorphisms when
\(n\geq4\)~\cite[Lemma~9]{UmirbaevII}. We identify \((M_n)_2\) with
\(\Lambda_F^2V\) via \([a,b]\mapsto a\wedge b\), and write \(m_2\) for
the quadratic component of \(m\in M_n'\).

\begin{corollary}
\label{cor:exponential}
Let \(F\) be any field, \(n\geq2\), and \(m\in M_n'\).
\begin{enumerate}
\item The exceptional automorphism \(\xi\) in \eqref{eq:exceptional} is
 stably wild.
\item If \((n-1)m_2\ne0\), then \(\exp(\operatorname{ad}m)\) is stably
 wild. In particular, \(\exp(\operatorname{ad}[x_1,x_2])\) is stably
 wild unless \(\operatorname{char}F\) divides \(n-1\).
\item If \(n\geq5\), then \(\exp(\operatorname{ad}m)\) is tame if and
 only if \((n-1)m_2=0\).
\end{enumerate}
\end{corollary}

In characteristic zero, Bahturin and Nabiyev claimed that every
nontrivial exponential automorphism of \(M_n\) is
wild~\cite{BahturinNabiyev}; as recalled above, the argument was
erroneous. Umirbaev proved that exponential
automorphisms of lower degree at least five are tame for \(n\geq4\)
when \(\operatorname{char}F\ne3\), and for \(n\geq5\) over every
field~\cite{UmirbaevI}. Corollary~\ref{cor:exponential} gives the exact
answer for \(n\geq5\): in characteristic zero, \(\exp(\operatorname{ad}m)\)
is wild if and only if \(m\) has a nonzero quadratic component, and then
it is stably wild. In particular, for \(n\geq5\) exponential automorphisms of
lower degree four are tame as well, over every field.

\subsection*{Stable tameness and primitive systems}
Since \(\omega\) is compatible with stabilization,
Theorem~\ref{thm:quotient} makes it a complete stable invariant.

\begin{corollary}
\label{cor:stable-tameness}
Let \(F\) be any field and \(n\geq2\), and write an automorphism of
\(M_n\) as \(\alpha=\eta g\) with \(\eta\in\IAut(M_n)\) and
\(g\in\GL(V)\). Then \(\alpha\) is stably tame if and only if
\(\omega(\eta)=0\). In that case its extension to \(M_N\) is tame for
every \(N\geq\max(n,5)\).
\end{corollary}

In particular, in ranks three and four every wild automorphism with
\(\omega(\eta)=0\) becomes tame after stabilization; detecting such
wildness requires unstable invariants.

A \emph{primitive system} of \(M_n\) is a tuple \((f_1,\ldots,f_k)\) that
is part of a free generating set; it is \emph{tame} if it is the image of
\((x_1,\ldots,x_k)\) under a tame automorphism. A relative version of
\(\omega\) shows that wildness is invisible on small systems and first
appears on systems of \(n-1\) elements.

\begin{theorem}
\label{thm:primitive}
Let \(F\) be any field and \(n\geq5\). Every primitive system of \(M_n\)
with at most \(n-2\) elements is tame; in particular, every primitive
element of \(M_n\) is tame. On the other hand, the primitive system
\[
 \bigl(x_1+[[x_2,x_n],x_1],\ x_2,\ \ldots,\ x_{n-1}\bigr)
\]
is not tame, although all its subsystems with \(n-2\) elements are tame.
\end{theorem}

Primitive systems of \(n-1\) elements have a complete invariant with
values in \(W\otimes_F(V/W)\), where \(W\) is the span of their linear
parts (Proposition~\ref{prop:primitive-systems}). Like
Theorem~\ref{thm:quotient}, Corollary~\ref{cor:stable-tameness} and
Theorem~\ref{thm:primitive} use Umirbaev's generation theorem. For free
Lie algebras and free metabelian groups, by contrast, the corresponding
invariants vanish identically (Section~\ref{sec:groups}), in accordance
with the theorems of Cohn and of Bachmuth--Mochizuki and Roman'kov. In
particular, \(\omega\) is an obstruction to lifting automorphisms of
\(M_n\) to free Lie algebras.

\subsection*{Lifting along the derived series}
Let \(L_n^{(0)}=L_n\) and \(L_n^{(k+1)}=[L_n^{(k)},L_n^{(k)}]\), and let
\(S_{n,c}=L_n/L_n^{(c)}\) be the free solvable Lie algebra of rank \(n\) and
derived length \(c\), so that \(S_{n,2}=M_n\). For \(c\geq2\), every
automorphism of \(S_{n,c}\) preserves its second derived algebra
\(S_{n,c}''\) and therefore induces an automorphism of
\(S_{n,c}/S_{n,c}''=M_n\); an automorphism of \(M_n\) is \emph{induced
from}, or \emph{lifts to}, \(S_{n,c}\) if it arises in this way. Tame
automorphisms of \(M_n\) are induced from every \(S_{n,c}\). For free metabelian groups of
rank at least four every automorphism is tame, and hence induced by an
automorphism of the free group and of every free solvable group. For free
metabelian Lie algebras the obstruction already appears one step up the
derived series.

\begin{theorem}
\label{thm:lifting}
Let \(F\) be any field and \(c\geq3\).
\begin{enumerate}
\item The cubic Chein automorphism \(\chi\) \((n\geq3)\), the Lie analogue
 \(\Phi\) of Anick's automorphism \((n=4)\) and the exceptional automorphism
 \(\xi\) \((n\geq2)\) are not induced by automorphisms of \(S_{n,c}\).
 Neither are their extensions fixing finitely many additional free
 generators.
\item If \(n\geq5\), the image of \(\Aut(S_{n,c})\to\Aut(M_n)\) is
 \(\TAut(M_n)\).
\end{enumerate}
\end{theorem}

Thus, for \(n\geq5\), an automorphism of \(M_n\) lifts to \(S_{n,3}\) if and
only if it lifts to \(L_n\). Like Theorem~\ref{thm:quotient}, part (ii) uses
Umirbaev's generation theorem; part (i) does not. The proof, in Section~\ref{sec:lifting}, shows
that \(\omega\) vanishes on every automorphism induced from
\(L_n/[\gamma_3L_n,\gamma_3L_n]\), where \(\gamma_3L_n=[[L_n,L_n],L_n]\);
this algebra is a common quotient of \(L_n\) and of every \(S_{n,c}\) with
\(c\geq3\). The Fox Jacobian of such a lift is invertible over the
enveloping algebra of the free nilpotent Lie algebra \(L_n/\gamma_3L_n\),
whose \(K_1\)-group is \(F^\times\) by Quillen's theorem~\cite{Quillen73},
and \(\omega\) factors through a quotient of that ring. In characteristic
zero, by contrast, every automorphism of \(M_n\) lifts to the free
(nilpotent of class two)-by-abelian Lie algebra, by a lemma of Kofinas and
Papistas (Remark~\ref{rem:lifting-nilpotent-by-abelian}).

\section{The coefficient algebra}
\label{sec:coefficient}

We fix the following conventions. Composition is \(PQ=P\circ Q\),
and the group commutator is \([P,Q]=PQP^{-1}Q^{-1}\).
For a unital associative ring \(B\) and \(i\ne j\), the matrix
\(e_{ij}(b)\) is the identity matrix with additional entry \(b\) in
position \((i,j)\). We use the stable groups
\[
 \GL(B)=\varinjlim_r\GL_r(B),\qquad
 E(B)=\langle e_{ij}(b)\rangle,\qquad
 K_1(B)=\GL(B)/E(B),
\]
with stabilization \(g\mapsto\operatorname{diag}(g,1)\), and write
\(K_1\) additively: \([PQ]=[P]+[Q]\). For a two-sided ideal \(\fa\) of
\(B\), we write \([B,\fa]\) for the additive subgroup generated by the
elements \(bc-cb\) with \(b\in B\) and \(c\in\fa\).

Let \(\A_n\) be the algebra \eqref{eq:coefficient-intro}, graded by
degree in the \(U_i\) (the defining relators are homogeneous), and put
\[
 C_{ij}=U_iU_j-U_jU_i,\qquad
 \Delta=\ker(\epsilon:\A_n\to F),\qquad
 I=(C_{ij}:1\leq i,j\leq n),
\]
where the augmentation \(\epsilon\) sends every \(U_i\) to \(0\).
Thus \(I\) is the commutator ideal, and we write \(u_i\) for the image
of \(U_i\) in \(\A_n/I\). For \(a=\sum_ia_ix_i\in V\) we write
\(\bar a=\sum_ia_iU_i\). The defining relators \(U_i[U_j,U_k]\) span the
space of all elements \(\bar a[\bar b,\bar c]\) with \(a,b,c\in V\), so
every \(g\in\GL(V)\) induces an automorphism of \(\A_n\) with
\(\bar a\mapsto\overline{g(a)}\).

\begin{lemma}
\label{lem:coefficient-properties}
The algebra \(\A_n\) has the following properties:
\[
 \Delta I=0,\qquad I^2=0,\qquad
 \A_n/I\cong F[u_1,\ldots,u_n].
\]
The underlying vector space has basis consisting of \(1\) and the words
\[
 U_iU_{j_1}\cdots U_{j_r},
 \qquad j_1\leq\cdots\leq j_r,\quad r\geq0.
\]
In particular, \(\A_n\) has no defining relations in degree two.
\end{lemma}

\begin{proof}
The defining relations say \(U_iU_jU_k=U_iU_kU_j\). Multiplying them on
both sides shows that the defining ideal is spanned by the differences
of two words related by a swap of adjacent letters, neither of which is
the first letter. Such swaps preserve the first letter and the multiset
of the remaining letters, and any two words with the same first letter
and the same multiset are related by a chain of them. Hence the
displayed words span \(\A_n\). They are linearly independent: the linear
map from \(F\langle U_1,\ldots,U_n\rangle\) to the vector space with basis
the displayed words, sending each word to the displayed word with the same
first letter and the same multiset of remaining letters, vanishes on the
defining ideal and is the identity on the displayed words.

If \(w=vU_k\) is a word of positive length, then \(wC_{ij}=v(U_kC_{ij})=0\).
Since \(\Delta\) is an ideal spanned by positive words,
\(d(aC_{ij}b)=(da)C_{ij}b=0\) for \(d\in\Delta\) and \(a,b\in\A_n\);
hence \(\Delta I=0\). As \(I\subseteq\Delta\), also \(I^2=0\). The
quotient \(\A_n/I\) is the polynomial ring by its presentation.
\end{proof}

\begin{proposition}
\label{prop:trace-quotient}
We have \([\A_n,I]=I\Delta\), and \(I\Delta\) consists of the elements of
\(I\) whose homogeneous component of degree two vanishes. There is a
\(\GL(V)\)-equivariant isomorphism of vector spaces
\[
 I/[\A_n,I]\cong\Lambda_F^2V,\qquad
 [\bar a,\bar b]\longmapsto a\wedge b;
\]
in particular \(C_{ij}\mapsto x_i\wedge x_j\).
\end{proposition}

\begin{proof}
For \(a=\alpha+d\) with \(\alpha\in F\) and \(d\in\Delta\), and for
\(c\in I\), Lemma~\ref{lem:coefficient-properties} gives
\([a,c]=dc-cd=-cd\); hence \([\A_n,I]=I\Delta\). Since
\(\Delta C_{ij}=0\), the ideal \(I\) is spanned by the elements
\(C_{ij}b\) with \(b\) homogeneous. Those with \(\deg b>0\) span the part
of \(I\) of degree at least three and lie in \(I\Delta\), while
\(I\Delta\) has no component of degree two. Hence \(I/I\Delta\) is the
degree-two part of \(I\), which has basis \(C_{ij}\), \(i<j\), by
Lemma~\ref{lem:coefficient-properties}. The alternating bilinear map
\((a,b)\mapsto[\bar a,\bar b]\) therefore induces an isomorphism
\(\Lambda_F^2V\to I/[\A_n,I]\), equivariant because both sides transform
by the same substitutions.
\end{proof}

\section{The Fox Jacobian}
\label{sec:fox}

Let \(\A_n^n\) be the free right \(\A_n\)-module of columns with basis
\(e_1,\ldots,e_n\), and let \(\A_n^-\) be \(\A_n\) with the commutator
bracket. The rule \(\alpha\triangleright X=-X\alpha\) is a left action of
the Lie algebra \(\A_n^-\) on \(\A_n^n\), so we may form the semidirect
product Lie algebra
\[
 \fg_n=\A_n^-\ltimes\A_n^n,\qquad
 [(\alpha,X),(\beta,Y)]=(\alpha\beta-\beta\alpha,\;X\beta-Y\alpha).
\]

\begin{proposition}
\label{prop:fox-descent}
There is a unique Lie algebra homomorphism
\((\rho,D):M_n\to\fg_n\) with \((\rho,D)(x_i)=(U_i,e_i)\). Thus
\(\rho:M_n\to\A_n^-\) is a Lie homomorphism with \(\rho(x_i)=U_i\), and
\(D:M_n\to\A_n^n\) is the \(F\)-linear map determined by
\begin{equation}
\label{eq:fox-definition}
 D(x_i)=e_i,\qquad
 D([u,v])=D(u)\rho(v)-D(v)\rho(u).
\end{equation}
Moreover \(\rho(M_n)\subseteq\Delta\), \(\rho(M_n')\subseteq I\),
\(D(M_n')\subseteq\Delta^n\), where \(\Delta^n\subseteq\A_n^n\) denotes
the columns with entries in \(\Delta\), and
\begin{equation}
\label{eq:fundamental-fox}
 (U_1,\ldots,U_n)\,D(f)=\rho(f)\qquad(f\in M_n).
\end{equation}
\end{proposition}

\begin{proof}
The universal property of the free Lie algebra gives a unique
homomorphism \((\rho,D):L_n\to\fg_n\) with these values. Since the
\(U_i\) lie in \(\Delta\) and \(\Delta\) is closed under commutators,
\(\rho(L_n)\subseteq\Delta\); hence \(\rho(L_n')\subseteq I\), and
\eqref{eq:fox-definition} gives \(D(L_n')\subseteq\Delta^n\). For
\(p,q\in L_n'\),
\[
 \bigl[(\rho(p),D(p)),(\rho(q),D(q))\bigr]
 =\bigl(\rho(p)\rho(q)-\rho(q)\rho(p),\;
 D(p)\rho(q)-D(q)\rho(p)\bigr)=0,
\]
because \(I^2=0\) and \(\Delta I=0\). As \(L_n''\) is spanned by such
brackets, \((\rho,D)\) factors through \(M_n\). Finally,
\eqref{eq:fundamental-fox} holds on generators and is preserved by
\eqref{eq:fox-definition}.
\end{proof}

Note that \(\rho(a)=\bar a\) for \(a\in V\), and that \(D\) maps
\((M_n)_d\) into the degree \(d-1\) part of \(\A_n^n\). We write
\(D_i(f)\) for the \(i\)-th entry of \(D(f)\). Injectivity of
\((\rho,D)\) is never needed.

Let \(\varphi\) be an endomorphism of \(M_n\). The elements
\(\rho(\varphi(x_i))\) lie in \(\Delta\) and their commutators lie in
\(I\); since \(\Delta I=0\), there is a unique algebra endomorphism
\(\widehat\varphi\) of \(\A_n\) with
\(\widehat\varphi(U_i)=\rho(\varphi(x_i))\). The \emph{full Fox
Jacobian} \(J(\varphi)\in\Mat_n(\A_n)\) is the matrix whose \(j\)-th
column is \(D(\varphi(x_j))\). Its augmentation is the matrix of the
linear map \(\varphi_{\mathrm{lin}}\) induced on \(V\). For
\(g\in\GL(V)\), the map \(\widehat g\) is the substitution of
Section~\ref{sec:coefficient}, and \(J(g)\) is the scalar matrix of
\(g\).

\begin{proposition}[Chain rule]
\label{prop:chain-rule}
For endomorphisms \(\varphi,\psi\) of \(M_n\) and \(f\in M_n\),
\begin{equation}
\label{eq:chain-rule-f}
 \rho(\varphi(f))=\widehat\varphi(\rho(f)),\qquad
 D(\varphi(f))=J(\varphi)\,\widehat\varphi(D(f)),
\end{equation}
and
\begin{equation}
\label{eq:chain-rule}
 \widehat{\varphi\psi}=\widehat\varphi\,\widehat\psi,\qquad
 J(\varphi\psi)=J(\varphi)\,\widehat\varphi(J(\psi)).
\end{equation}
If \(\varphi\) is an automorphism, then \(\widehat\varphi\) is an
automorphism preserving \(\Delta\) and \(I\), and
\(J(\varphi)^{-1}=\widehat\varphi(J(\varphi^{-1}))\).
\end{proposition}

\begin{proof}
The map \(\fg_n\to\fg_n\),
\((\alpha,X)\mapsto(\widehat\varphi(\alpha),J(\varphi)\widehat\varphi(X))\),
is a Lie algebra homomorphism, because \(\widehat\varphi\) is a ring
homomorphism and left multiplication by \(J(\varphi)\) commutes with
right multiplication by elements of \(\A_n\). Composed with
\((\rho,D)\), it agrees with \((\rho,D)\circ\varphi\) on every \(x_i\);
this proves \eqref{eq:chain-rule-f}. Evaluating \eqref{eq:chain-rule-f}
at \(f=\psi(x_j)\) gives \eqref{eq:chain-rule}. If \(\varphi\) is
invertible, \eqref{eq:chain-rule} for
\(\varphi\varphi^{-1}=\varphi^{-1}\varphi=\id\) shows that
\(\widehat{\varphi^{-1}}\) inverts \(\widehat\varphi\) and, after
applying \(\widehat\varphi\) to the second identity, that
\(\widehat\varphi(J(\varphi^{-1}))\) is a two-sided inverse of
\(J(\varphi)\). Finally, \(\widehat\varphi\) maps the \(U_i\) into
\(\Delta\) and commutators to commutators, so it preserves \(\Delta\)
and \(I\).
\end{proof}

\begin{proposition}
\label{prop:tame-jacobian}
If \(\varphi\in\TAut(M_n)\), then
\[
 [J(\varphi)]=[\det(\varphi_{\mathrm{lin}})]
 \quad\text{in }K_1(\A_n),
\]
where the class on the right is that of a scalar. In particular,
\([J(\varphi)]=0\) for every \(\varphi\in\mathcal T_n\).
\end{proposition}

\begin{proof}
Let \(\sigma\) be elementary, with \(\sigma(x_k)=\alpha x_k+f\) and
\(f\) independent of \(x_k\). By \eqref{eq:fox-definition}, the elements
of \(M_n\) on which \(D_k\) vanishes form a subalgebra, which contains
every \(x_j\) with \(j\ne k\); hence \(D_k(f)=0\). With \(d_i=D_i(f)\),
\[
 J(\sigma)=
 \Bigl(\prod_{i\ne k}e_{ik}(d_i\alpha^{-1})\Bigr)
 \operatorname{diag}(1,\ldots,\alpha,\ldots,1),
\]
so \([J(\sigma)]=[\alpha]\). Ring endomorphisms of \(\A_n\) map
elementary matrices to elementary matrices and fix scalars. Writing
\(\varphi=\sigma_1\cdots\sigma_r\) and iterating \eqref{eq:chain-rule},
\(J(\varphi)\) is the product of the matrices
\(\widehat{\sigma_1\cdots\sigma_{j-1}}(J(\sigma_j))\), whose classes are
the \([\alpha_j]\). Hence \([J(\varphi)]=[\alpha_1\cdots\alpha_r]
=[\det\varphi_{\mathrm{lin}}]\), which is \(0\) for IA automorphisms.
\end{proof}

\begin{remark}
\label{rem:commutative}
Proposition~\ref{prop:tame-jacobian} places no restriction on the
intermediate factors of a tame word: they may move every generator,
including generators adjoined in a stabilization. Reducing modulo \(I\)
gives the commutative Fox Jacobian
\(\bar J(\varphi)\in\GL_n(F[u_1,\ldots,u_n])\). For
\(\varphi\in\IAut(M_n)\) its determinant is a unit with augmentation
\(1\), so \(\bar J(\varphi)\in\SL_n(F[u_1,\ldots,u_n])\), and for
\(n\geq3\) this group is generated by elementary
matrices~\cite{Suslin}. The commutative Jacobian therefore carries no
\(K_1\)-obstruction; the noncommutative coefficients are essential.
\end{remark}

\section{Relative \texorpdfstring{\(K_1\)}{K1} and a square-zero trace}
\label{sec:k-theory}

For a unital ring \(B\) and a two-sided ideal \(\fa\), put
\(\GL(B,\fa)=\ker\bigl(\GL(B)\to\GL(B/\fa)\bigr)\), let
\(E(B,\fa)\) be the normal closure in \(E(B)\) of the elementary
matrices \(e_{ij}(c)\) with \(c\in\fa\), and put
\(K_1(B,\fa)=\GL(B,\fa)/E(B,\fa)\);
see~\cite[III, Definition~2.2]{Weibel}. For every unital ring and ideal
there is an exact sequence
\begin{equation}
\label{eq:relative-exact}
 K_2(B)\longrightarrow K_2(B/\fa)
 \longrightarrow K_1(B,\fa)\longrightarrow K_1(B)
 \longrightarrow K_1(B/\fa);
\end{equation}
here \(K_2\) is Milnor's group~\cite[\S5]{Milnor}, and for the sequence
see~\cite[III, Theorem~5.7.1]{Weibel} or~\cite[\S6]{Milnor}.

\begin{lemma}
\label{lem:square-zero-trace}
If \(\fa^2=0\), then the trace induces an isomorphism
\[
 \tr:K_1(B,\fa)\xrightarrow{\ \cong\ }\fa/[B,\fa],
 \qquad
 [1+X]\longmapsto\tr(X)\pmod{[B,\fa]},
\]
natural for homomorphisms of pairs.
\end{lemma}

\begin{proof}
Every element of \(\GL(B,\fa)\) has the form \(1+X\) with entries of
\(X\) in \(\fa\), and \((1+X)(1+Y)=1+X+Y\) because \(\fa^2=0\). Thus
\(1+X\mapsto X\) identifies \(\GL(B,\fa)\) with the additive group of
matrices over \(\fa\), and the trace is additive and compatible with
stabilization. For a matrix \(P\) over \(B\) and a matrix \(Q\) over
\(\fa\), \(\tr(PQ)-\tr(QP)=\sum_{i,j}[P_{ij},Q_{ji}]\in[B,\fa]\). Hence
\(\tr(gXg^{-1})\equiv\tr(X)\) modulo \([B,\fa]\), so the trace vanishes
on every conjugate of an elementary matrix \(e_{ij}(c)\) with \(c\in\fa\),
and therefore on \(E(B,\fa)\). The induced map is clearly surjective.

For injectivity, let \(E_{ij}\) denote the matrix units. The group
\(E(B,\fa)\) contains \(1+cE_{ij}\) for \(i\ne j\) and \(c\in\fa\), and,
for \(b\in B\), also
\[
 e_{ij}(b)\,(1+cE_{ji})\,e_{ij}(b)^{-1}
 =1+cE_{ji}+bcE_{ii}-cbE_{jj}-bcbE_{ij}.
\]
Hence it contains \(1+bcE_{ii}-cbE_{jj}\). Taking \(b=1\) gives
\(1+c(E_{ii}-E_{jj})\), and combining the two gives \(1+(bc-cb)E_{ii}\).
These elements generate the group of all \(1+X\) with
\(\tr X\in[B,\fa]\), which is therefore contained in \(E(B,\fa)\).
Naturality is clear.
\end{proof}

\begin{lemma}
\label{lem:trace-injection}
Let \(B\) be a unital \(F\)-algebra and \(\fa\) an ideal with
\(B/\fa\cong F[u_1,\ldots,u_s]\) as \(F\)-algebras. Then the natural map
\(K_1(B,\fa)\to K_1(B)\) is injective.
\end{lemma}

\begin{proof}
Polynomial homotopy invariance, applied successively to a field and its
polynomial rings, shows that the inclusion of constants induces an
isomorphism \(K_2(F)\cong K_2(F[u_1,\ldots,u_s])\);
see~\cite[V, Theorem~6.3]{Weibel}. The inclusion of constants
\(F\to B/\fa\) factors through \(B\), so \(K_2(B)\to K_2(B/\fa)\) is
surjective. Exactness of \eqref{eq:relative-exact} proves injectivity.
\end{proof}

\begin{remark}
\label{rem:k-theory}
Regularity is used only for the polynomial rings in the homotopy
invariance theorem, not for \(B\), and no ring section \(B/\fa\to B\) is
required. The classical groups in \eqref{eq:relative-exact} agree with
the higher \(K\)-groups used in homotopy invariance;
see~\cite[IV, Corollaries~1.7.1 and~7.2]{Weibel}. In degree one, the
same theorem gives \(K_1(F[u_1,\ldots,u_s])\cong K_1(F)=F^\times\),
induced by augmentation.
\end{remark}

\begin{lemma}
\label{lem:rank-one}
Let \(R\) be a ring, let \(a\in R^n\) be a column and \(b\) a row of
length \(n\). Then \(I_n+ab\) is invertible if and only if \(1+ba\) is,
and in that case \([I_n+ab]=[1+ba]\) in \(K_1(R)\).
\end{lemma}

\begin{proof}
If \(Q=(I_n+ab)^{-1}\), then \(1-bQa\) inverts \(1+ba\); if
\(r=(1+ba)^{-1}\), then \(I_n-arb\) inverts \(I_n+ab\). In
\(\GL_{n+1}(R)\),
\[
 \begin{pmatrix}I_n+ab&-a\\0&1\end{pmatrix}
 \begin{pmatrix}I_n&0\\b&1\end{pmatrix}
 =\begin{pmatrix}I_n&-a\\b&1\end{pmatrix}
 =\begin{pmatrix}I_n&0\\b&1\end{pmatrix}
 \begin{pmatrix}I_n&-a\\0&1+ba\end{pmatrix}.
\]
Block unitriangular matrices are products of elementary matrices, and
the two outer factors are \(\operatorname{diag}(I_n+ab,1)\) and
\(\operatorname{diag}(I_n,1+ba)\), each multiplied by such a matrix.
Taking classes gives \([I_n+ab]=[1+ba]\).
\end{proof}

\section{The Fox trace and stable wildness}
\label{sec:fox-trace}

Let \(\varphi\in\IAut(M_n)\). The augmentation of \(J(\varphi)\) is
\(I_n\), so the image of \([J(\varphi)]\) in
\(K_1(\A_n/I)=K_1(F[u_1,\ldots,u_n])\cong F^\times\) is trivial
(Remark~\ref{rem:k-theory}). By \eqref{eq:relative-exact} and
Lemma~\ref{lem:trace-injection}, \([J(\varphi)]\) is the image of a
unique class \(\kappa(\varphi)\in K_1(\A_n,I)\). Using
Lemma~\ref{lem:square-zero-trace} and
Proposition~\ref{prop:trace-quotient}, we define
\[
 \omega(\varphi)=\tr\kappa(\varphi)\in I/[\A_n,I]\cong\Lambda_F^2V.
\]
In practice, uniqueness of the lift means: if \(Y\in\GL(\A_n,I)\) has
the same class as \(J(\varphi)\) in \(K_1(\A_n)\), then
\begin{equation}
\label{eq:omega-practice}
 \kappa(\varphi)=[Y]\in K_1(\A_n,I),\qquad
 \omega(\varphi)=\tr(Y-1).
\end{equation}

\begin{theorem}
\label{thm:omega}
Let \(n\geq2\).
\begin{enumerate}
\item The map \(\omega:\IAut(M_n)\to(\Lambda_F^2V,+)\) is a
 homomorphism, and \(\omega(\mathcal T_n)=0\).
\item If \(\alpha\in\Aut(M_n)\), then
 \(\omega(\alpha\varphi\alpha^{-1})
 =(\Lambda^2\alpha_{\mathrm{lin}})\,\omega(\varphi)\).
\item Let \(N\geq n\), regard \(V\) as a subspace of \(V_N=M_N/M_N'\),
 and let \(\varphi^{(N)}\in\IAut(M_N)\) extend \(\varphi\) by fixing
 \(x_{n+1},\ldots,x_N\). Then \(\omega(\varphi^{(N)})=\omega(\varphi)\)
 in \(\Lambda_F^2V\subseteq\Lambda_F^2V_N\).
\end{enumerate}
In particular, every \(\varphi\in\IAut(M_n)\) with
\(\omega(\varphi)\ne0\) is stably wild.
\end{theorem}

\begin{proof}
(i) Since \(\varphi\) is IA, \(\widehat\varphi(U_i)=U_i+q_i\) with
\(q_i=\rho(\varphi(x_i)-x_i)\in I\). As \(\Delta I=I^2=0\),
\[
 \widehat\varphi(C_{ij})=C_{ij}+q_iU_j-q_jU_i\equiv C_{ij}
 \pmod{I\Delta}.
\]
Since the classes of the \(C_{ij}\) span \(I/[\A_n,I]\)
(Proposition~\ref{prop:trace-quotient}), \(\widehat\varphi\) acts trivially
on \(I/[\A_n,I]\). Let \(\widehat\varphi_*\) be the map on
\(K_1(\A_n,I)\) induced by the automorphism \(\widehat\varphi\) of the pair
\((\A_n,I)\) (Proposition~\ref{prop:chain-rule}); by naturality,
\(\tr\circ\widehat\varphi_*=\tr\). The chain rule
\(J(\varphi\psi)=J(\varphi)\widehat\varphi(J(\psi))\) gives
\([J(\varphi\psi)]=[J(\varphi)]+[\widehat\varphi(J(\psi))]\) in
\(K_1(\A_n)\), and the right side is the image of
\(\kappa(\varphi)+\widehat\varphi_*\kappa(\psi)\in K_1(\A_n,I)\). By
uniqueness of lifts,
\(\kappa(\varphi\psi)=\kappa(\varphi)+\widehat\varphi_*\kappa(\psi)\),
hence \(\omega(\varphi\psi)=\omega(\varphi)+\omega(\psi)\). If
\(\varphi\in\mathcal T_n\), then \([J(\varphi)]=0\) by
Proposition~\ref{prop:tame-jacobian}, so \(\kappa(\varphi)=0\).

(ii) For \(g\in\GL(V)\) with matrix \(G\), \eqref{eq:chain-rule} gives
\(J(g\varphi g^{-1})=G\,\widehat g(J(\varphi))\,G^{-1}\), whose class is
that of \(\widehat g(J(\varphi))\). By uniqueness,
\(\kappa(g\varphi g^{-1})=\widehat g_*\kappa(\varphi)\), and
\(\widehat g\) acts on \(I/[\A_n,I]\cong\Lambda_F^2V\) as
\(\Lambda^2g\). For general \(\alpha\), write \(\alpha=\eta g\) with
\(g=\alpha_{\mathrm{lin}}\) and \(\eta\in\IAut(M_n)\), and use (i).

(iii) Let \(j:\A_n\to\A_N\) and \(\iota:M_n\to M_N\) be the
homomorphisms with \(U_i\mapsto U_i\) and \(x_i\mapsto x_i\). The map
\((\alpha,X)\mapsto\bigl(j(\alpha),(j(X),0)\bigr)\) is a Lie
homomorphism \(\fg_n\to\fg_N\). Composed with \((\rho,D)\) for \(M_n\),
it agrees with \((\rho,D)\circ\iota\) for \(M_N\) on generators, hence
everywhere. Therefore
\(J(\varphi^{(N)})=\operatorname{diag}(j(J(\varphi)),I_{N-n})\), so
\(\kappa(\varphi^{(N)})=j_*\kappa(\varphi)\), and (iii) follows because
\(j\) induces the inclusion \(\Lambda_F^2V\subseteq\Lambda_F^2V_N\) on
trace quotients.

Finally, if \(\omega(\varphi)\ne0\) and some \(\varphi^{(N)}\) were
tame, then \(\varphi^{(N)}\in\mathcal T_N\), and (i) and (iii) would
give \(\omega(\varphi)=0\).
\end{proof}

\begin{lemma}[Chein formula]
\label{lem:chein-formula}
Let \(\varphi\in\IAut(M_n)\) satisfy \(\varphi(x_k)=x_k+f\) and
\(\varphi(x_j)=x_j\) for \(j\ne k\). Then \(D_k(f)\in I\), and
\(\omega(\varphi)\) is the class of \(D_k(f)\). It depends only on the
homogeneous component of degree three of \(f\).
\end{lemma}

\begin{proof}
Here \(J(\varphi)=I_n+D(f)\,e_k^{\top}\), where \(e_k^{\top}\) is the
\(k\)-th unit row. By Lemma~\ref{lem:rank-one}, \(1+D_k(f)\) is
invertible and \([J(\varphi)]=[1+D_k(f)]\). Its image in
\(F[u_1,\ldots,u_n]\) is a unit with augmentation \(1\); since the units
of a polynomial ring over a field are the nonzero constants, it equals
\(1\); thus \(D_k(f)\in I\), and \eqref{eq:omega-practice} with
\(Y=1+D_k(f)\) gives the class of \(D_k(f)\). Since \(D\) lowers degrees
by one, the degree-two component of \(D_k(f)\) comes from the cubic
component of \(f\), and by Proposition~\ref{prop:trace-quotient} it
determines the class.
\end{proof}

\begin{remark}
\label{rem:umirbaev-consistency}
In particular \(\omega\) vanishes on Chein automorphisms without cubic
terms. This agrees with~\cite[Theorem~1]{UmirbaevI}, by which Chein
automorphisms whose nonlinear terms have degree at least four are tame
for \(n\geq5\).
\end{remark}

\begin{proposition}
\label{prop:k1-coefficient}
The map
\[
 K_1(\A_n)\longrightarrow F^\times\times(\Lambda_F^2V,+),\qquad
 [X]\longmapsto\bigl(\det\epsilon(X),\
 \tr\kappa\bigl(X\epsilon(X)^{-1}\bigr)\bigr),
\]
is an isomorphism; here \(\epsilon(X)\) is the matrix over \(F\) obtained by applying the
augmentation \(\epsilon\) to the entries of \(X\), and
\(\kappa\) denotes the unique lift to \(K_1(\A_n,I)\). In particular, if
\(\varphi=\eta g\) with \(\eta\in\IAut(M_n)\) and \(g\in\GL(V)\), then
\([J(\varphi)]\) corresponds to \((\det g,\omega(\eta))\): the
\(K_1\)-class of the full Fox Jacobian carries exactly the determinant of
the linear part and the invariant \(\omega\).
\end{proposition}

\begin{proof}
By \eqref{eq:relative-exact}, Lemma~\ref{lem:trace-injection} and
Remark~\ref{rem:k-theory}, there is an exact sequence
\[
 0\longrightarrow K_1(\A_n,I)\longrightarrow K_1(\A_n)\longrightarrow
 K_1(F[u_1,\ldots,u_n])\cong F^\times\longrightarrow0,
\]
split by the inclusion of scalars. By Lemma~\ref{lem:square-zero-trace}
and Proposition~\ref{prop:trace-quotient},
\(K_1(\A_n,I)\cong I/[\A_n,I]\cong\Lambda_F^2V\). The projection of
\([X]\) to the kernel is \([X]-[\epsilon(X)]=[X\epsilon(X)^{-1}]\), which
gives the displayed formula. Finally, \eqref{eq:chain-rule} gives
\(J(\eta g)=J(\eta)\,\widehat\eta(J(g))=J(\eta)G\), where \(G\) is the
scalar matrix of \(g\).
\end{proof}

\subsection{Proofs of Theorems~\ref{thm:chein} and~\ref{thm:lie-anick}}

\begin{proof}[Proof of Theorem~\ref{thm:chein}]
Put \(c=[t,z]\), write \(T,Z,W\) for the variables \(U_i\) of \(\A_n\) that correspond to
the generators \(t,z,w\), and put \(C=TZ-ZT\). Since \(\chi\) fixes \(c\) and
\([c,[c,w]]=0\), the map \(w\mapsto w-[c,w]\), fixing the other
generators, inverts \(\chi\); thus \(\chi\in\IAut(M_n)\). By
\eqref{eq:fox-definition},
\begin{equation}
\label{eq:chein-derivative}
 D([c,w])=(e_tZ-e_zT)W-e_wC.
\end{equation}
Hence \(D_w([c,w])=-C\), and Lemma~\ref{lem:chein-formula} gives
\(\omega(\chi)=-t\wedge z\ne0\). By Theorem~\ref{thm:omega}, \(\chi\) is
stably wild.
\end{proof}

\begin{proof}[Proof of Theorem~\ref{thm:lie-anick}]
Let \(h=[t,x]-[y,z]\). The Jacobi identity and metabelianity give
\[
 \Phi(h)-h=[t,[h,z]]-[[t,h],z]=[h,[t,z]]=0,
\]
so \((x-[h,z],\,y-[t,h],\,z,t)\) inverts \(\Phi\), and
\(\Phi\in\IAut(M_4)\). Writing \(X,Y,Z,T\) for the variables of \(\A_4\) that correspond to
\(x,y,z,t\),
\[
 \rho(h)=TX-XT-YZ+ZY,\qquad
 D(h)=e_tX-e_xT-e_yZ+e_zY,
\]
and the changed columns of \(J(\Phi)\) are
\[
 D(\Phi(x))=e_x+D(h)Z-e_z\rho(h),\qquad
 D(\Phi(y))=e_y+e_t\rho(h)-D(h)T.
\]
In the order \((x,y,z,t)\), the last two columns are unit vectors, so
\(J(\Phi)\) is block lower triangular with diagonal blocks \(I_2\) and
\begin{equation}
\label{eq:anick-block}
 M=\begin{pmatrix}
 1-TZ&T^2\\
 -Z^2&1+ZT
 \end{pmatrix}
 =I_2+uv,\qquad
 u=\binom{-T}{-Z},\quad v=(Z,-T).
\end{equation}
Hence \([J(\Phi)]=[M]\). As \(vu=TZ-ZT=C\), Lemma~\ref{lem:rank-one}
gives \([M]=[1+C]\), and \(1+C\in\GL(\A_4,I)\). By
\eqref{eq:omega-practice}, \(\omega(\Phi)=t\wedge z\ne0\), and
Theorem~\ref{thm:omega} shows that \(\Phi\) is stably wild.
\end{proof}

\begin{remark}
\label{rem:cohn}
Reducing \eqref{eq:anick-block} modulo \(I\) gives the matrix
\(\bar M\in\SL_2(F[t,z])\) below. With \((x,y)=(-z,t)\) it becomes Cohn's
matrix:
\[
 \bar M=\begin{pmatrix}1-tz&t^2\\-z^2&1+tz\end{pmatrix},
 \qquad
 \begin{pmatrix}1+xy&y^2\\-x^2&1-xy\end{pmatrix}.
\]
Cohn proved that the latter is not a product of elementary matrices over
\(F[x,y]\)~\cite{Cohn66}; it is the classical
witness of \(E_2\ne\SL_2\) for polynomial rings in two variables, where
\(E_r(R)\) denotes the subgroup of \(\SL_r(R)\) generated by elementary
matrices. That
obstruction is unstable: \(\operatorname{diag}(\bar M,1)\in E_3(F[t,z])\)
by Suslin's theorem~\cite{Suslin}, so the commutative Jacobian of
\(\Phi\) carries no \(K_1\)-information (Remark~\ref{rem:commutative}).
Over \(\A_4\), the lift \(M=I_2+uv\) satisfies \(vu=C\) instead of
\(vu=0\), and Lemma~\ref{lem:rank-one} turns Cohn's unstable phenomenon
into the stable class \([M]=[1+C]\ne0\). In this sense \(\omega\) is a
noncommutative stabilization of Cohn's obstruction.
\end{remark}

\subsection{Exponential automorphisms}

Let \(m\in M_n'\). The derivation \(\operatorname{ad}m\) maps \(M_n\)
into the abelian ideal \(M_n'\), so \((\operatorname{ad}m)^2=0\) and
\([[m,a],[m,b]]=0\) for all \(a,b\). Hence
\(\exp(\operatorname{ad}m)=\id+\operatorname{ad}m\) is an endomorphism,
with inverse \(\exp(\operatorname{ad}(-m))\), and it is IA. As in the
introduction, \(m_2\in(M_n)_2=\Lambda_F^2V\) denotes the quadratic
component of \(m\).

\begin{proposition}
\label{prop:exponential}
For every \(n\geq2\) and \(m\in M_n'\),
\[
 \omega\bigl(\exp(\operatorname{ad}m)\bigr)=-(n-1)\,m_2.
\]
\end{proposition}

\begin{proof}
Put \(\rho=\rho(m)\in I\) and \(U=(U_1,\ldots,U_n)\). By
\eqref{eq:fox-definition}, the \(i\)-th column of the Jacobian is
\(D(x_i+[m,x_i])=e_i(1-\rho)+D(m)U_i\). Since \(U_i\rho=0\), this means
\[
 J\bigl(\exp(\operatorname{ad}m)\bigr)
 =\bigl(I_n+D(m)\,U\bigr)\,(1-\rho)I_n .
\]
By \eqref{eq:fundamental-fox}, \(U\,D(m)=\rho\), so
Lemma~\ref{lem:rank-one} gives \([I_n+D(m)U]=[1+\rho]=-[1-\rho]\), the
last equality because \((1+\rho)(1-\rho)=1\). Hence
\([J(\exp(\operatorname{ad}m))]=(n-1)[1-\rho]=[1-(n-1)\rho]\), and
\eqref{eq:omega-practice} gives \(\omega(\exp(\operatorname{ad}m))=-(n-1)\)
times the class of \(\rho\). By Proposition~\ref{prop:trace-quotient},
that class is determined by the degree-two component
\(\rho(m_2)\) of \(\rho\), which corresponds to \(m_2\) because
\(\rho([a,b])=[\bar a,\bar b]\).
\end{proof}

\begin{proof}[Proof of Corollary~\ref{cor:exponential}(i) and~(ii)]
(ii) By Proposition~\ref{prop:exponential},
\(\omega(\exp(\operatorname{ad}m))=-(n-1)m_2\ne0\), and
Theorem~\ref{thm:omega} shows that \(\exp(\operatorname{ad}m)\) is
stably wild. For \(m=[x_1,x_2]\) we have \(m_2=x_1\wedge x_2\).

(i) The automorphism \(\xi\) extends \(\exp(\operatorname{ad}[x_1,x_2])\)
from \(M_2\) to \(M_n\), fixing \(x_3,\ldots,x_n\). By
Proposition~\ref{prop:exponential} with \(n=2\) and
Theorem~\ref{thm:omega}(iii), \(\omega(\xi)=-x_1\wedge x_2\ne0\) over
every field, so \(\xi\) is stably wild by Theorem~\ref{thm:omega}.
\end{proof}

As a check, \(\exp(\operatorname{ad}[x_1,x_2])\) on \(M_n\) is the
product of \(\xi\) with the \(n-2\) commuting cubic maps
\(x_i\mapsto x_i+[[x_1,x_2],x_i]\), \(i\geq3\). Each of these has
invariant \(-x_1\wedge x_2\) by Lemma~\ref{lem:chein-formula}, and indeed
\(-(n-1)=-1-(n-2)\).

\section{The quotient by tame IA automorphisms}
\label{sec:tame-quotient}

Throughout this section \(F\) is arbitrary and \(n\geq3\); from
Lemma~\ref{lem:elementary-cubic-commutator} on we assume \(n\geq5\).
Since \(\IAut(M_n)\) is the kernel of the action on \(V\), the subgroup
\(\mathcal T_n\) is normal in \(\TAut(M_n)\). Lie brackets with more than
two entries are left normed. For \(\lambda\in V^*\), we write
\(\Lie(\ker\lambda)\) for the subalgebra generated by \(\ker\lambda\),
and \(\Lie(\ker\lambda)'\) for its derived algebra, the elements of
\(\Lie(\ker\lambda)\) without component of degree one. For \(x\in V\) we
write \(x\lambda\) for the operator \(u\mapsto\lambda(u)x\) on \(V\). As
\(M_n\) is free on every basis of \(V\), a formula giving the image of each
\(u\in V\), such as \eqref{eq:elementary-linear-form} below, defines a
unique endomorphism of \(M_n\).

By~\cite[Lemma~1(a)]{UmirbaevII}, \(\mathcal T_n\) is generated by the
linear conjugates of elementary IA automorphisms. (Each elementary map is
a linear elementary map composed with an elementary IA map; in a tame IA
word, move the linear factors to the right, where their product is
trivial.) These linear conjugates are exactly the maps
\begin{equation}
\label{eq:elementary-linear-form}
 E_{\lambda,f}(u)=u+\lambda(u)f\quad(u\in V),\qquad
 0\ne\lambda\in V^*,\quad f\in\Lie(\ker\lambda)'.
\end{equation}
Indeed, the elementary IA automorphism \(x_k\mapsto x_k+f\), with \(f\) in
the derived algebra of the subalgebra generated by the \(x_j\), \(j\ne k\),
is \(E_{x_k^*,f}\), where \(x_k^*\) is the \(k\)-th coordinate functional;
for \(g\in\GL(V)\) one has \(gE_{\lambda,f}g^{-1}=E_{\lambda g^{-1},g(f)}\);
and every \(E_{\lambda,f}\) is elementary with respect to a basis of \(V\)
that consists of a basis of \(\ker\lambda\) and a vector \(v\) with
\(\lambda(v)=1\).
By~\cite[Corollary~4]{UmirbaevII}, for \(n\geq5\) and every field,
\(\Aut(M_n)\) is generated by \(\GL(V)\) and the two automorphisms
\begin{equation}
\label{eq:quotient-generation}
 x_1\longmapsto x_1+[x_2,x_3],\qquad
 x_1\longmapsto x_1+[[x_2,x_3],x_1],
\end{equation}
each fixing the other generators. Within the proof of Theorem~\ref{thm:quotient}, this
generation theorem is used only in
Proposition~\ref{prop:tame-ia-normal}(ii).

\subsection{Cubic maps and target transfer}

Let \(W\subseteq V\) be a plane with basis \(a,b\), and put \(c=[a,b]\).
For \(K\in\End(V)\) with \(K(W)=0\), define
\[
 \Gamma_c(K)(u)=u+[c,K(u)]\qquad(u\in V).
\]
This map fixes \(W\) pointwise and hence fixes \(c\). Since
\([M_n',M_n']=0\), substitution gives
\begin{equation}
\label{eq:fixed-head-addition}
 \Gamma_c(K)\Gamma_c(K')=\Gamma_c(K+K'),\qquad
 \Gamma_c(K)^{-1}=\Gamma_c(-K),
\end{equation}
and for \(g\in\GL(V)\),
\begin{equation}
\label{eq:cubic-linear-conjugation}
 g\,\Gamma_c(K)\,g^{-1}=\Gamma_{g(c)}(gKg^{-1}),
 \qquad g(c)=[g(a),g(b)].
\end{equation}
If \(\mu\in V^*\) vanishes on \(W\) and \(\mu(v)=1\), the pair
\((v,\mu)\) is \emph{admissible} for \(c\), and we put
\begin{equation}
\label{eq:cubic-target}
 \gamma(c;v,\mu)=\Gamma_c(v\mu):\quad
 u\longmapsto u+\mu(u)[c,v].
\end{equation}
In a basis consisting of \(v\) and a basis of \(\ker\mu\) beginning with
\(a,b\), this is the map \(v\mapsto v+[[a,b],v]\). Hence the maps
\(\gamma(c;v,\mu)\) are exactly the linear conjugates of \(\chi\), and
\(\gamma(c;v,\mu)^{-1}=\gamma(-c;v,\mu)\), where \(-c=[-a,b]\). We also
put \(\gamma(0;v,\mu)=\id\).

\begin{lemma}[Target transfer]
\label{lem:cubic-target-transfer}
If \(K(W)=0\) and \(\tr K=0\), then \(\Gamma_c(K)\in\mathcal T_n\). In
particular, for admissible pairs \((v_0,\mu_0)\) and \((v,\mu)\),
\[
 \gamma(c;v_0,\mu_0)\gamma(c;v,\mu)^{-1}
 =\Gamma_c(v_0\mu_0-v\mu)\in\mathcal T_n.
\]
\end{lemma}

\begin{proof}
Let \(\mathcal K\) be the set of \(K\) with \(K(W)=0\) and
\(\Gamma_c(K)\in\mathcal T_n\). By \eqref{eq:fixed-head-addition} it is
an additive group, and by \eqref{eq:cubic-linear-conjugation} and the
normality of \(\mathcal T_n\) in \(\TAut(M_n)\), it is stable under
conjugation by elements of \(\GL(V)\) fixing \(W\) pointwise. Extend
\(a,b\) to a basis \(a,b,r_1,\ldots,r_{n-2}\) of \(V\), and let
\(r_1^*,\ldots,r_{n-2}^*\) be the functionals that vanish on \(W\) and
are dual to the \(r_j\). If \(x\in W+\sum_{i\ne j}Fr_i\), then
\(\Gamma_c(xr_j^*)\) is the automorphism \(r_j\mapsto r_j+[c,x]\) fixing
\(a\), \(b\) and the \(r_i\) with \(i\ne j\). It is elementary with
respect to the free generating set \(a,b,r_1,\ldots,r_{n-2}\), hence a
linear conjugate of an elementary IA automorphism, so
\(xr_j^*\in\mathcal K\). For \(i\ne j\)
and \(\alpha\in F\), the linear map \(g=1+r_ir_j^*\) fixes \(W\)
pointwise, and \(g(r_jr_i^*)g^{-1}=(r_j+r_i)(r_i^*-r_j^*)\); hence
\[
 \alpha(r_ir_i^*-r_jr_j^*)
 =g(\alpha r_jr_i^*)g^{-1}-\alpha r_jr_i^*+\alpha r_ir_j^*
 \in\mathcal K.
\]
Every \(K\) with \(K(W)=0\) equals \(\sum_jK(r_j)r_j^*\). Its diagonal
part \(\sum_jr_j^*(K(r_j))\,r_jr_j^*\) has trace \(\tr K\). If
\(\tr K=0\), this diagonal part is a sum of the differences just
displayed, and the rest of \(K\) is a sum of operators \(xr_j^*\) of
the first kind. Thus \(K\in\mathcal K\). The last assertion follows from
\eqref{eq:fixed-head-addition} and
\(\tr(v_0\mu_0-v\mu)=\mu_0(v_0)-\mu(v)=0\).
\end{proof}

\subsection{Elementary commutators and normality}

\begin{lemma}
\label{lem:elementary-cubic-commutator}
Let \(n\geq5\), let \(E=E_{\lambda,f}\) be as in
\eqref{eq:elementary-linear-form}, and let
\(\phi=\gamma(c;v_0,\mu_0)\) with \(c=[a,b]\ne0\). Then
\([E,\phi]\in\mathcal T_n\).
\end{lemma}

\begin{proof}
Every element of \(\Lie(\ker\lambda)'\) is a sum of brackets
\(f_j=[\ell_j,m_j,t_{j1},\ldots,t_{jk_j}]\) with all entries in
\(\ker\lambda\). The maps \(E_{\lambda,f_j}\) fix \(\ker\lambda\)
pointwise, hence fix every \(f_i\); so they commute, and their product
is \(E\). Since
\begin{equation}
\label{eq:product-commutator}
 [E_1E_2,\phi]=E_1[E_2,\phi]E_1^{-1}\,[E_1,\phi],
\end{equation}
we may assume that \(f=[\ell,m,t_1,\ldots,t_k]\).

As \(n\geq5\), there is \(0\ne\mu\in V^*\) vanishing on \(a,b,\ell,m\).
For every \(v\) with \(\mu(v)=1\), the map \(\gamma=\gamma(c;v,\mu)\)
fixes \(f\): it fixes \(\ell\) and \(m\), and it changes each \(t_i\) by
an element of \(M_n'\), which does not affect a bracket whose first
entry already lies in \(M_n'\). By
Lemma~\ref{lem:cubic-target-transfer},
\(\tau=\phi\gamma^{-1}\in\mathcal T_n\), and
\begin{equation}
\label{eq:transfer-commutator}
 [E,\phi]=E\tau E^{-1}\,[E,\gamma]\,\tau^{-1}.
\end{equation}
It therefore suffices to find \(v\) with \([E,\gamma]\in\mathcal T_n\).

If \(\lambda(a)=\lambda(b)=0\), then \(E\) fixes \(c\), and
\(E([c,v])=[c,v]+\lambda(v)[c,f]=[c,v]\). Together with
\(\gamma(f)=f\), this shows that \(E\gamma\) and \(\gamma E\) both send
\(u\in V\) to \(u+\lambda(u)f+\mu(u)[c,v]\); hence \([E,\gamma]=1\).

Otherwise \(\lambda\) and \(\mu\) are linearly independent, and we
choose \(v\in\ker\lambda\) with \(\mu(v)=1\) and \(s\in\ker\mu\) with
\(\lambda(s)=1\). Put
\(\eta=\lambda(a)b-\lambda(b)a\in\ker\lambda\cap\ker\mu\). Then
\(E(c)=c+[f,\eta]\), and \(E\) fixes \(v\), \(f\) and \(\eta\), so
\[
 E\gamma E^{-1}(u)=u+\mu(u)\bigl[c+[f,\eta],v\bigr]\qquad(u\in V).
\]
This map fixes \(\ker\mu\) pointwise, hence fixes \(c\), and it fixes
\([c,v]\) because it changes \(v\) by an element of \(M_n'\). Multiplying
by \(\gamma^{-1}\) therefore gives
\begin{equation}
\label{eq:elementary-cubic-direct}
 [E,\gamma](u)=u+\mu(u)[[f,\eta],v].
\end{equation}
Now \(g=[f,v]\in\Lie(\ker\lambda)'\) and
\(k=[s,\eta]\in\Lie(\ker\mu)'\), so
\(E_{\lambda,g},E_{\mu,k}\in\mathcal T_n\). As above, \(E_{\mu,k}\)
fixes \(f\); since \(E_{\mu,k}(v)=v+k\) and \([f,k]=0\), it also fixes
\(g\). Moreover \(E_{\lambda,g}\) fixes \(g\) and
\(E_{\lambda,g}(k)=[s+g,\eta]=k+[g,\eta]\). Hence
\(E_{\lambda,g}E_{\mu,k}E_{\lambda,g}^{-1}(u)=u+\mu(u)\bigl(k+[g,\eta]\bigr)\);
this map fixes \(\ker\mu\) pointwise, hence fixes \(k\), and so
\([E_{\lambda,g},E_{\mu,k}](u)=u+\mu(u)[g,\eta]\). Finally, the Jacobi
identity and metabelianity give
\([g,\eta]=[[f,v],\eta]=[[f,\eta],v]+[f,[v,\eta]]=[[f,\eta],v]\).
Hence
\begin{equation}
\label{eq:coupled-elementary-commutator}
 [E,\gamma]=[E_{\lambda,g},E_{\mu,k}]\in\mathcal T_n.
\end{equation}
\end{proof}

\begin{proposition}
\label{prop:tame-ia-normal}
Let \(n\geq5\), and let \(\cH_n\subseteq\IAut(M_n)\) be the subgroup
generated by \(\mathcal T_n\) and all maps \(\gamma(c;v,\mu)\).
\begin{enumerate}
\item Every map \(\gamma(c;v,\mu)\) normalizes \(\mathcal T_n\). Hence
 \(\mathcal T_n\) is normal in \(\cH_n\), and \(\cH_n/\mathcal T_n\) is
 abelian, generated by the classes of the maps \(\gamma(c;v,\mu)\).
\item \(\cH_n=\IAut(M_n)\), and \(\mathcal T_n\) is normal in
 \(\Aut(M_n)\).
\end{enumerate}
\end{proposition}

\begin{proof}
(i) Let \(\phi=\gamma(c;v,\mu)\), and let \(E\) be a generator
\eqref{eq:elementary-linear-form} of \(\mathcal T_n\). By
Lemma~\ref{lem:elementary-cubic-commutator},
\(\phi E^{-1}\phi^{-1}=E^{-1}[E,\phi]\in\mathcal T_n\). As
\(\phi^{-1}=\gamma(-c;v,\mu)\) has the same form, every
\(\gamma(c;v,\mu)\) normalizes \(\mathcal T_n\). Given
\(\gamma([a,b];v_1,\mu_1)\) and \(\gamma([p,q];v_2,\mu_2)\), choose
\(\mu\ne0\) vanishing on \(a,b,p,q\) and \(v\) with \(\mu(v)=1\). By
Lemma~\ref{lem:cubic-target-transfer}, their classes are those of
\(\gamma([a,b];v,\mu)\) and \(\gamma([p,q];v,\mu)\). Both products of
these two maps send \(u\in V\) to
\(u+\mu(u)\bigl([[a,b],v]+[[p,q],v]\bigr)\), so they commute.

(ii) By \eqref{eq:quotient-generation}, moving the linear factors of a
word to the right writes every automorphism as a product of linear
conjugates of the maps \eqref{eq:quotient-generation} and their
inverses, followed by its linear part; for IA automorphisms the linear
part is trivial. Linear conjugates of the quadratic map lie in
\(\mathcal T_n\), and those of the cubic map and its inverse are maps
\(\gamma(c;v,\mu)\). Hence \(\IAut(M_n)=\cH_n\). The generators
\eqref{eq:quotient-generation} and \(\GL(V)\) normalize \(\mathcal T_n\)
by (i) and by the normality of \(\mathcal T_n\) in \(\TAut(M_n)\).
\end{proof}

\subsection{The exterior-square map}

We write the abelian group \(\cH_n/\mathcal T_n\) additively. For
\(a,b\in V\), let \(\beta(a,b)\) be the class of \(\gamma([a,b];v,\mu)\)
for any admissible pair \((v,\mu)\). By
Lemma~\ref{lem:cubic-target-transfer} it does not depend on the pair,
and \(\beta(a,b)=0\) if \(a,b\) are dependent.

\begin{proposition}
\label{prop:exterior-surjection}
Let \(n\geq5\). There is a surjective homomorphism of additive groups
\[
 \Theta:\Lambda_F^2V\longrightarrow\cH_n/\mathcal T_n,
 \qquad
 \Theta(a\wedge b)=\beta(a,b),
\]
equivariant for conjugation by \(\GL(V)\).
\end{proposition}

\begin{proof}
Given \(a,a',b\in V\), choose \(\mu\ne0\) vanishing on all three and
\(v\) with \(\mu(v)=1\). Substitution gives
\(\gamma([a,b];v,\mu)\gamma([a',b];v,\mu)=\gamma([a+a',b];v,\mu)\), so
\(\beta\) is additive in the first variable, and likewise in the second.
For \(\alpha\in F\), the equality \([\alpha a,b]=[a,\alpha b]\) gives
\(\beta(\alpha a,b)=\beta(a,\alpha b)\) and \(\beta(\alpha a,a)=0\).
These balanced biadditive relations induce a homomorphism from the
additive group of \(V\otimes_FV\), which kills the \(F\)-span of the
tensors \(a\otimes a\) because \(\alpha(a\otimes a)=(\alpha a)\otimes a\).
It therefore factors through \(\Lambda_F^2V\). No vector-space structure
on \(\cH_n/\mathcal T_n\) is needed, and characteristic two is allowed.
Surjectivity holds by Proposition~\ref{prop:tame-ia-normal}(i).
Equivariance follows from \eqref{eq:cubic-linear-conjugation}, which
gives
\(g\gamma([a,b];v,\mu)g^{-1}=\gamma([g(a),g(b)];g(v),\mu g^{-1})\).
\end{proof}

\subsection{Proof of Theorem~\ref{thm:quotient}}

\begin{proof}[Proof of Theorem~\ref{thm:quotient}]
Let \((v,\mu)\) be admissible for \([a,b]\ne0\). As \(a,b\) are linearly
independent elements of the hyperplane \(\ker\mu\) and \(\mu(v)=1\), there
is \(g\in\GL(V)\) with \(g(x_1)=a\), \(g(x_2)=b\), \(g(x_3)=v\), and
\(g(x_i)\in\ker\mu\) for \(i\geq4\); then \(\mu\circ g\) is the coordinate
functional \(x_3^*\). By
\eqref{eq:cubic-linear-conjugation}, \(\gamma([a,b];v,\mu)\) is the
conjugate by \(g\) of the map \(x_3\mapsto x_3+[[x_1,x_2],x_3]\), whose
invariant is \(-x_1\wedge x_2\) by the proof of
Theorem~\ref{thm:chein}. Theorem~\ref{thm:omega}(ii) gives
\begin{equation}
\label{eq:cubic-global-trace}
 \omega\bigl(\gamma([a,b];v,\mu)\bigr)=-a\wedge b.
\end{equation}
By Theorem~\ref{thm:omega}(i), \(\omega\) induces a homomorphism
\(\overline\omega:\cH_n/\mathcal T_n\to\Lambda_F^2V\), and
\eqref{eq:cubic-global-trace} says that
\(\overline\omega\,\Theta=-\id\). Since \(\Theta\) is surjective,
\(\Theta\) and \(\overline\omega\) are isomorphisms. By
Proposition~\ref{prop:tame-ia-normal}(ii), \(\cH_n=\IAut(M_n)\) and
\(\mathcal T_n\) is normal in \(\Aut(M_n)\). Hence
\(\ker\omega=\mathcal T_n\), and \(\omega\) identifies
\(\IAut(M_n)/\mathcal T_n\) with \(\Lambda_F^2V\), equivariantly by
Theorem~\ref{thm:omega}(ii), sending the class of
\(w\mapsto w+[[a,b],w]\) to \(-a\wedge b\).

The action on \(V\) gives an exact sequence
\(1\to\IAut(M_n)\to\Aut(M_n)\to\GL(V)\to1\), split by the linear
automorphisms. Passing to the quotient by \(\mathcal T_n\) and using
Theorem~\ref{thm:omega}(ii) gives
\(\Aut(M_n)/\mathcal T_n\cong(\Lambda_F^2V,+)\rtimes\GL(V)\).
Explicitly, the image of \(\alpha=\varphi g\), with
\(\varphi\in\IAut(M_n)\) and \(g\in\GL(V)\), is \((\omega(\varphi),g)\),
and \((c,g)(d,h)=\bigl(c+(\Lambda^2g)d,gh\bigr)\).
\end{proof}

\begin{remark}
\label{rem:dependence}
Within the proof of Theorem~\ref{thm:quotient}, only
Proposition~\ref{prop:tame-ia-normal}(ii) uses Umirbaev's generation
theorem. Without it, the argument still gives
\(\cH_n/\mathcal T_n\cong\Lambda_F^2V\) for \(n\geq5\). For every
\(n\geq3\), moreover, \eqref{eq:cubic-global-trace} and
Theorem~\ref{thm:omega} show that \(\omega\) maps \(\IAut(M_n)\) onto
\(\Lambda_F^2V\) and vanishes on \(\mathcal T_n\); over
\(\mathbf F_q\) this gives \([\IAut(M_n):\mathcal T_n]\geq q^{\binom n2}\)
for all \(n\geq3\). The hypothesis \(n\geq5\) enters only through
Lemma~\ref{lem:elementary-cubic-commutator} and
Proposition~\ref{prop:tame-ia-normal}, which need a nonzero functional
vanishing on four prescribed vectors.
\end{remark}

\begin{corollary}
\label{cor:finite-field-tame-index}
If \(F=\mathbf F_q\) and \(n\geq5\), then
\[
 [\IAut(M_n):\mathcal T_n]
 =[\Aut(M_n):\TAut(M_n)]
 =q^{\binom n2}.
\]
\end{corollary}

\begin{proof}
The exterior square of an \(n\)-dimensional \(\mathbf F_q\)-vector space
has \(q^{\binom n2}\) elements. Under the semidirect-product
identification in Theorem~\ref{thm:quotient}, the subgroup
\(\TAut(M_n)/\mathcal T_n\) is \(\{0\}\rtimes\GL(V)\), because a tame
automorphism and its linear part differ by an element of
\(\mathcal T_n\). The index of this complement is the order of the
additive exterior square, giving both equalities.
\end{proof}

\begin{proof}[Proof of Corollary~\ref{cor:exponential}(iii)]
The automorphism \(\exp(\operatorname{ad}m)\) is IA, so it is tame if and
only if it lies in \(\mathcal T_n\). By Theorem~\ref{thm:quotient},
\(\mathcal T_n=\ker\omega\) for \(n\geq5\), and
Proposition~\ref{prop:exponential} gives
\(\omega(\exp(\operatorname{ad}m))=-(n-1)m_2\).
\end{proof}

\begin{remark}
\label{rem:exceptional}
For \(n\geq5\), Theorem~\ref{thm:quotient} and
\(\omega(\xi)=-x_1\wedge x_2\) show that \(\xi\) is congruent modulo
\(\mathcal T_n\) to the cubic Chein map
\(x_3\mapsto x_3+[[x_1,x_2],x_3]\). Thus the exceptional automorphism is
wild for exactly the same reason as \(\chi\). Likewise, when
\(\operatorname{char}F\) divides \(n-1\), every exponential automorphism
of \(M_n\) is tame; for example, \(\exp(\operatorname{ad}[x_1,x_2])\) is
tame over \(\mathbf F_2\) for \(n=5\).
\end{remark}

\begin{remark}
\label{rem:anick-tame}
By the proofs of Theorems~\ref{thm:chein} and~\ref{thm:lie-anick},
\(\omega(\Phi)=t\wedge z=-\omega(\chi_x)\), where
\(\chi_x:x\mapsto x+[[t,z],x]\) fixes \(y,z,t\). Hence
\(\omega(\Phi\chi_x)=0\), and Theorems~\ref{thm:omega}(iii)
and~\ref{thm:quotient} show that the automorphism
\[
 \Phi\chi_x=\bigl(x+[h,z]+[[t,z],x],\ y+[t,h],\ z,\ t\bigr)
\]
of \(M_4\) becomes tame after adjoining one free generator.
\end{remark}

\begin{example}
\label{ex:sixteen-factor-cubic-commutator}
The identities above give short elementary words even when an
elementary map changes a head variable of the cubic map. In
\(M(t,z,w,x,y)\), put \(c=[t,z]\) and let
\[
 \chi:w\mapsto w+[c,w],\qquad
 G:z\mapsto z+[w,x].
\]
Define
\[
 L:y\mapsto y+w,\qquad Q:w\mapsto w+[c,y],\qquad R:y\mapsto y+[c,w],
\]
and
\[
 E_1:z\mapsto z+[[w,x],y],\qquad E_2:y\mapsto y+[t,z],
\]
all unlisted generators being fixed. As in the proof of
Lemma~\ref{lem:cubic-target-transfer}, with \(r_i=w\) and \(r_j=y\),
\(\tau=LQL^{-1}Q^{-1}R=\chi_w\chi_y^{-1}\), where
\(\chi_u:u\mapsto u+[c,u]\). Formulas \eqref{eq:transfer-commutator}
and \eqref{eq:coupled-elementary-commutator} give
\[
 [G,\chi]=G\tau G^{-1}\,[E_1,E_2]\,\tau^{-1}.
\]
Expanding \(\tau\), \([E_1,E_2]\) and \(\tau^{-1}\) gives sixteen
elementary factors, all fixing \(t\).
\end{example}

\subsection{Stable tameness and primitive systems}

\begin{proof}[Proof of Corollary~\ref{cor:stable-tameness}]
For \(N\geq n\), the extension \(\alpha^{(N)}\) equals
\(\eta^{(N)}g^{(N)}\) with \(g^{(N)}\) linear, so \(\alpha^{(N)}\) is
tame if and only if \(\eta^{(N)}\in\mathcal T_N\). If \(\omega(\eta)=0\),
then \(\omega(\eta^{(N)})=0\) by Theorem~\ref{thm:omega}(iii), and for
\(N\geq\max(n,5)\) Theorem~\ref{thm:quotient} gives
\(\eta^{(N)}\in\mathcal T_N\). Conversely, if
\(\eta^{(N)}\in\mathcal T_N\) for some \(N\), then
\(\omega(\eta)=\omega(\eta^{(N)})=0\) by Theorem~\ref{thm:omega}.
\end{proof}

For example, by Lemma~\ref{lem:chein-formula} every IA Chein
automorphism without cubic terms is stably tame, in every rank. By
Proposition~\ref{prop:exponential}, \(\exp(\operatorname{ad}[x_1,x_2])\)
on \(M_3\) is stably wild if \(\operatorname{char}F\ne2\) and stably tame
if \(\operatorname{char}F=2\).

For \(0\leq k<n\), let \(W_k\subseteq V\) be the span of
\(x_1,\ldots,x_k\), and let \(S_k\subseteq\IAut(M_n)\) be the subgroup of
IA automorphisms fixing \(x_1,\ldots,x_k\).

\begin{lemma}
\label{lem:stabilizer-values}
Let \(n\geq4\).
\begin{enumerate}
\item If \(k\leq n-2\), then \(\omega(S_k)=\Lambda_F^2V\).
\item \(\omega(S_{n-1})=\Lambda_F^2W_{n-1}\).
\end{enumerate}
\end{lemma}

\begin{proof}
A map \(\gamma([a,b];v,\mu)\) with \(\mu(W_k)=0\) fixes
\(x_1,\ldots,x_k\), and its invariant is \(-a\wedge b\) by
\eqref{eq:cubic-global-trace}. Such a map with prescribed \(a,b\) exists
whenever \(\dim(W_k+Fa+Fb)\leq n-1\).

(i) If \(k\leq n-3\), this holds for all \(a,b\), so the subgroup
\(\omega(S_k)\) contains every \(a\wedge b\). If \(k=n-2\), it holds
whenever \(a\in W_k\), which gives
\(\Lambda_F^2W_{n-2}+W_{n-2}\wedge V\). The remaining summand
\(Fx_{n-1}\wedge x_n\) comes from the extension of
\(\exp(\operatorname{ad}\lambda[x_{n-1},x_n])\), \(\lambda\in F\), from
the free metabelian Lie algebra on \(x_{n-1},x_n\). It fixes
\(x_1,\ldots,x_{n-2}\) and has invariant \(-\lambda\,x_{n-1}\wedge x_n\)
by Proposition~\ref{prop:exponential} and Theorem~\ref{thm:omega}(iii),
applied after a permutation of the generators that brings \(x_{n-1},x_n\)
to the first two places (Theorem~\ref{thm:omega}(ii)).

(ii) The maps \(\gamma([a,b];x_n,x_n^*)\) with \(a,b\in W_{n-1}\) lie in
\(S_{n-1}\), so \(\Lambda_F^2W_{n-1}\subseteq\omega(S_{n-1})\).
Conversely, let \(\psi\in S_{n-1}\), so that \(\psi(x_n)=x_n+f\) with
\(f\in M_n'\). By Lemma~\ref{lem:chein-formula}, \(D_n(f)\in I\), and
\(\omega(\psi)\) is the class of \(D_n(f_3)\), where \(f_3\) is the cubic
component of \(f\). By the Jacobi identity,
\[
 f_3=h+\sum_{j<n,\;j\leq l}\beta_{jl}\,[[x_n,x_j],x_l],
\]
where \(h\) is a combination of brackets \([[x_s,x_t],x_l]\) with
\(s,t<n\). Here \(D_n([[x_s,x_t],x_l])=-\delta_{ln}C_{st}\), while
\(D_n([[x_n,x_j],x_l])\equiv u_ju_l\) modulo \(I\). Since \(D_n(f_3)\) is
the degree-two component of \(D_n(f)\in I\), all \(\beta_{jl}\) vanish.
Hence \(D_n(f_3)\) is a combination of the \(C_{st}\) with \(s,t<n\), and
\(\omega(\psi)\in\Lambda_F^2W_{n-1}\).
\end{proof}

\begin{proposition}
\label{prop:primitive-systems}
Let \(n\geq5\), let \(P=(f_1,\ldots,f_k)\) be a primitive system, and let
\(\alpha\in\Aut(M_n)\) satisfy \(\alpha(x_i)=f_i\) for \(i\leq k\).
Write \(\alpha=\eta g\) with \(\eta\in\IAut(M_n)\) and \(g\in\GL(V)\),
and let \(W_P=g(W_k)\) be the span of the linear parts of the \(f_i\).
\begin{enumerate}
\item If \(k\leq n-2\), then \(P\) is tame.
\item If \(k=n-1\), then the class \(\omega_P\) of \(\omega(\eta)\) in
 \(\Lambda_F^2V/\Lambda_F^2W_P\cong W_P\otimes_F(V/W_P)\) depends only on
 \(P\), and \(P\) is tame if and only if \(\omega_P=0\).
\end{enumerate}
\end{proposition}

\begin{proof}
The automorphisms extending \(P\) are the products \(\alpha\psi\) with
\(\psi\) fixing \(x_1,\ldots,x_k\). Write \(\psi=\psi_0h\), where
\(h\in\GL(V)\) is the linear part of \(\psi\); then \(h\) fixes
\(x_1,\ldots,x_k\), and \(\psi_0\in S_k\). Since
\(\alpha\psi=\eta\,(g\psi_0g^{-1})\,(gh)\), the IA part of \(\alpha\psi\)
is \(\eta\,g\psi_0g^{-1}\), and Theorem~\ref{thm:omega} gives
\[
 \omega(\eta\,g\psi_0g^{-1})=\omega(\eta)+(\Lambda^2g)\,\omega(\psi_0).
\]
By Theorem~\ref{thm:quotient}, \(\alpha\psi\) is tame if and only if
this vanishes. Hence \(P\) is tame if and only if
\(\omega(\eta)\in(\Lambda^2g)\,\omega(S_k)\), and the class of
\(\omega(\eta)\) modulo \((\Lambda^2g)\,\omega(S_k)\) depends only on
\(P\): replacing \(\alpha\) by \(\alpha\psi\) changes \(\omega(\eta)\) by an
element of \((\Lambda^2g)\,\omega(S_k)\) and \(g\) by \(gh\), and
\((\Lambda^2(gh))\,\omega(S_k)=(\Lambda^2g)\,\omega(hS_kh^{-1})
=(\Lambda^2g)\,\omega(S_k)\) because \(h\) fixes \(x_1,\ldots,x_k\). By
Lemma~\ref{lem:stabilizer-values}, \((\Lambda^2g)\,\omega(S_k)\)
is \(\Lambda_F^2V\) if \(k\leq n-2\), and \(\Lambda_F^2W_P\) if
\(k=n-1\).
\end{proof}

\begin{proof}[Proof of Theorem~\ref{thm:primitive}]
The first assertion is Proposition~\ref{prop:primitive-systems}(i). The
displayed system is the image of \((x_1,\ldots,x_{n-1})\) under
\(\alpha=\gamma([x_2,x_n];x_1,x_1^*)\), which is IA with
\(\omega(\alpha)=-x_2\wedge x_n\) by \eqref{eq:cubic-global-trace}. Here
\(W_P=W_{n-1}\) and \(x_2\wedge x_n\notin\Lambda_F^2W_{n-1}\), so the
system is not tame by Proposition~\ref{prop:primitive-systems}(ii). Its
subsystems with \(n-2\) elements are tame by part (i).
\end{proof}

\section{Eight elementary factors for every finite degree}
\label{sec:eight-factor-approximation}

Throughout this section \(F\) is arbitrary, \(n\geq4\), and the free
generators of \(M_n\) include \(t,z,w,x\); the automorphisms below fix
all other generators. Write \(M_{n,\geq d}\) for the ideal of elements
whose homogeneous components all have degree at least \(d\). Thus two
endomorphisms agree through degree \(d\) if their generator images are
congruent modulo \(M_{n,\geq d+1}\).

Let \(\A_2=F\langle T,Z\rangle/(TC,ZC)\), with \(C=TZ-ZT\), be the case
\(n=2\) of \eqref{eq:coefficient-intro}, and write \(\A_{2,\geq d}\) for
its ideal of elements of degree at least \(d\). For \(a\in M_n\) put
\(aT=[a,t]\) and \(aZ=[a,z]\). The Jacobi identity gives
\(aC=[a,[t,z]]\), and \(aTC=aZC=0\) because \(M_n'\) is abelian. Hence
\(\A_2\) acts on \(M_n\) by right operators, and an operator of degree
\(d\) raises Lie degree by \(d\). In particular \(C^2=0\) and
\(\chi(w)=w-wC\), so on the pair \((w,x)\) the maps \(\chi\) and
\(\chi^{-1}\) have coefficient matrices \(\operatorname{diag}(1-C,1)\)
and \(\operatorname{diag}(1+C,1)\).

For \(r\in\A_2\), let \(E_{12}(r)\) and \(E_{21}(r)\) be the
elementary automorphisms
\[
 E_{12}(r):x\longmapsto x+wr,\qquad
 E_{21}(r):w\longmapsto w+xr,
\]
with inverses \(E_{12}(-r)\) and \(E_{21}(-r)\); we use the same notation
for the corresponding elementary \(2\times2\) matrices over \(\A_2\).
An automorphism \(\alpha\) fixing \(t\) and \(z\) satisfies
\(\alpha(ur)=\alpha(u)r\). Hence, recording the images of \(w\) and \(x\)
as the columns of a matrix over \(\A_2\), composition of such
automorphisms corresponds to matrix multiplication. We use this only for
expressions linear in \(w\) and \(x\); no faithfulness of the operator
representation is needed.

\begin{proposition}
\label{prop:eight-factor-word}
For \(m\geq1\), set
\[
 q=TZ,\qquad a_m=1+q+\cdots+q^{m-1}.
\]
Define the following product of eight elementary automorphisms:
\begin{align}
 W_m={}&E_{12}(T)E_{21}(Za_m)
 E_{12}\bigl(-(1-TZ)T\bigr)E_{21}(-Za_m^2)
 \notag\\[-2pt]
 &\hspace{1em}\cdot E_{12}(-ZT)E_{21}(1)
 E_{12}(Za_mT)E_{21}(-1+ZT).
 \label{eq:eight-factor-word}
\end{align}
Then \(W_m^{-1}\) agrees with \(\chi\) through ordinary Lie degree
\(2m+1\): for every free generator \(x_i\),
\begin{equation}
\label{eq:eight-factor-congruence}
 W_m^{-1}(x_i)-\chi(x_i)\in M_{n,\geq 2m+2}.
\end{equation}
The inverse is the explicit eight-factor word
\begin{align}
 W_m^{-1}={}&E_{21}(1-ZT)E_{12}(-Za_mT)
 E_{21}(-1)E_{12}(ZT)
 \notag\\[-2pt]
 &\hspace{1em}\cdot E_{21}(Za_m^2)
 E_{12}\bigl((1-TZ)T\bigr)E_{21}(-Za_m)E_{12}(-T).
 \label{eq:eight-factor-inverse}
\end{align}
\end{proposition}

\begin{proof}
Give \(T\) and \(Z\) degree one, and let \(\widehat\A_2\) be the degree
completion. Put \(a_\infty=\sum_{k\geq0}q^k=(1-TZ)^{-1}\). Then
\begin{equation}
\label{eq:approximation-resolvent-identities}
 1+TZa_\infty=a_\infty,\qquad
 (1-ZT)^{-1}=1+Za_\infty T,\qquad
 a_\infty C=C;
\end{equation}
the second identity follows from the first by direct multiplication, and
the third from \((TZ)C=T(ZC)=0\).

For elements \(a,b\) of a ring with \(1+ab\) and \(1+ba\) invertible,
direct multiplication gives
\[
 E_{12}(a)E_{21}(b)E_{12}\bigl(-(1+ab)^{-1}a\bigr)
 E_{21}\bigl(-(1+ba)b\bigr)
 =\operatorname{diag}\bigl(1+ab,(1+ba)^{-1}\bigr),
\]
and for a unit \(d\),
\[
 E_{12}(d-1)E_{21}(1)E_{12}(d^{-1}-1)E_{21}(-d)
 =\operatorname{diag}(d,d^{-1}).
\]
In the first identity take \(a=T\) and \(b=Za_\infty\). By
\eqref{eq:approximation-resolvent-identities},
\(1+ab=a_\infty\), \(1+ba=(1-ZT)^{-1}\), \((1+ab)^{-1}a=(1-TZ)T\) and
\((1+ba)b=Za_\infty^2\). In the second take \(d=1-ZT\), so that
\(d^{-1}-1=Za_\infty T\). Hence the word \(W_\infty\) obtained from
\eqref{eq:eight-factor-word} by replacing \(a_m\) with \(a_\infty\)
satisfies
\begin{equation}
\label{eq:eight-factor-completed-identity}
 W_\infty=\operatorname{diag}(a_\infty,1-ZT)\,
 \operatorname{diag}\bigl(1-ZT,(1-ZT)^{-1}\bigr)
 =\operatorname{diag}(1+C,1),
\end{equation}
because \(a_\infty(1-ZT)=a_\infty(1-TZ)+a_\infty C=1+C\).

Now \(a_m-a_\infty=-q^ma_\infty\) and
\(a_m^2-a_\infty^2=(a_m-a_\infty)a_m+a_\infty(a_m-a_\infty)\) have
degree at least \(2m\). So replacing \(a_\infty\) by \(a_m\) changes the
second and fourth factors of \(W_\infty\) by entries of degree at least
\(2m+1\), and the seventh by an entry of degree at least \(2m+2\). The
degree ideals are two-sided, and \(W_m^{\pm1}\) have polynomial entries,
so
\begin{equation}
\label{eq:eight-factor-matrix-congruence}
 W_m\equiv\operatorname{diag}(1+C,1),\qquad
 W_m^{-1}\equiv\operatorname{diag}(1-C,1)
 \pmod{\Mat_2(\A_{2,\geq2m+1})}.
\end{equation}
As an operator of degree \(d\) raises Lie degree by \(d\),
\eqref{eq:eight-factor-congruence} follows. No assumption on \(F\) was
used.
\end{proof}

\begin{proof}[Proof of Theorem~\ref{thm:approximation}]
Set \(\theta_m=W_m^{-1}\). Proposition~\ref{prop:eight-factor-word}
gives the required agreement through degree \(2m+1\), and
\eqref{eq:eight-factor-inverse} gives its eight elementary factors, each
fixing \(t\), \(z\) and every additional generator. Since \(\theta_m\)
agrees with the IA automorphism \(\chi\) in degree one, it is itself IA.
\end{proof}

\begin{remark}
\label{rem:sharp}
The bound \(2m+1\) is sharp. The second and fourth factors of \(W_m\)
differ from those of \(W_\infty\) by \(E_{21}\)-entries whose lowest
terms are \(-Zq^m\) and \(2Zq^m\), of degree \(2m+1\); the seventh
differs in degree at least \(2m+2\). Modulo positive degree, the
factors of \(W_\infty\) reduce to the identity, except
\(E_{21}(1)\) and \(E_{21}(-1)\) in positions six and eight, whose
product is the identity. Hence
\(W_m\equiv\operatorname{diag}(1+C,1)\,E_{21}(Zq^m)\) modulo degree
\(2m+2\), and therefore
\[
 \theta_m(w)-\chi(w)\equiv-xZq^m\pmod{M_{n,\geq2m+3}}.
\]
The element \(xZq^m=[x,z,t,z,\ldots,t,z]\) has degree \(2m+2\) and is
nonzero: modulo \(I\), its Fox derivative is
\((e_xu_z-e_zu_x)(u_tu_z)^m\).
\end{remark}

\begin{remark}
\label{rem:weighted}
There is also a weighted version. Give \(t\) weight zero and every other
generator weight one, and complete \(\A_2\) by the number of occurrences
of \(Z\). The series \(a_\infty\) still converges, and
\(a_m-a_\infty\) has \(Z\)-degree at least \(m\). The same comparison
shows that \(W_m^{-1}\) and \(\chi\) agree through weight \(m+1\), with
no bound on the number of occurrences of \(t\).
\end{remark}

The entries of \(W_\infty\) in
\eqref{eq:eight-factor-completed-identity} are infinite series; that
identity is used only to prove the finite congruences, and it is not a
polynomial elementary factorization of \(\chi^{-1}\). Each \(W_m^{\pm1}\)
is tame, whereas \(\chi\) is stably wild, so none of these finite
approximations equals \(\chi\).

\section{The obstruction and finite truncations}
\label{sec:truncations}

The trace quotient \(I/[\A_n,I]\) is concentrated in degree two, but
\(\omega\) is defined through the unique relative lift of the full
Jacobian class, not through the degree-two entries of the Jacobian. The
Lie Anick map shows that the two differ: the degree-two part of
\(\tr(J(\Phi)-I_4)\) is \(-TZ+ZT=-C\), whereas
\(\kappa(\Phi)=[1+C]\) has trace \(+C\). The next proposition shows
that the full coefficient algebra cannot be replaced by a truncation.

\begin{proposition}
\label{prop:truncated-class}
Let \(B=\A_2/\A_{2,\geq3}\), and let \(\fa=FC\) be the image of
\((C)\) in \(B\). The image of \(1+C\) has trivial class in \(K_1(B)\),
although its relative trace \(C\in\fa/[B,\fa]=\fa\) is nonzero.
\end{proposition}

\begin{proof}
In \(B\), the inverses of \(1+T\) and \(1+Z\) are \(1-T+T^2\) and
\(1-Z+Z^2\), and multiplication modulo degree three gives
\[
 (1+T)(1+Z)(1+T)^{-1}(1+Z)^{-1}=1+TZ-ZT=1+C.
\]
A commutator of units has trivial class in \(K_1\). On the other hand,
\(\fa=FC\) is nonzero, and \([B,\fa]=0\) for degree reasons.
\end{proof}

Thus \(K_1(B,\fa)\to K_1(B)\) is not injective.
Lemma~\ref{lem:trace-injection} applies to the full polynomial quotient
\(\A_2/(C)=F[T,Z]\), but not to the truncated quotient \(B/\fa\). This
is the point at which the full coefficient algebra is essential, and it
is why Theorem~\ref{thm:approximation} is compatible with
Theorem~\ref{thm:chein}.

\begin{remark}[Absolute and stable wildness]
\label{rem:absolute}
Shestakov and Umirbaev~\cite{ShestakovUmirbaev} call an automorphism
\emph{approximately tame} if, for every \(k\), it agrees through degree \(k\)
with some tame automorphism, and \emph{absolutely wild} otherwise; their
definitions make sense over every field. Their criterion is the divergence of
the tangent derivation, the lowest-degree homogeneous component of
\(\varphi-\id\), and they observe that Drensky's proof that
\(\exp(\operatorname{ad}[x_1,x_2])\) is wild in \(M_3\)~\cite{Drensky92}
shows that it is absolutely wild. The two notions are independent. By
Theorem~\ref{thm:approximation}, \(\chi\) is approximately tame for
\(n\geq4\), over every field, yet it is stably wild by
Theorem~\ref{thm:chein}. Conversely, for \(m=[[x_1,x_2],x_1]\) the
automorphism \(\exp(\operatorname{ad}m)\) of \(M_2\) is absolutely wild:
tame automorphisms of \(M_2\) are linear, and an IA automorphism that agrees
through every degree with linear automorphisms is the identity. But
\(m_2=0\), so it is stably tame by Proposition~\ref{prop:exponential} and
Corollary~\ref{cor:stable-tameness}.

The divergence cannot see \(\chi\). For \(M_n\) it takes values in
\(U/([U,U]+\operatorname{Rad}U)\), where \(U\) is \(\A_n\) up to passage to the
opposite ring and the Jacobson radical \(\operatorname{Rad}U\) equals
\(I\) (see the proof
of~\cite[Theorem~2]{ShestakovUmirbaev}). It therefore factors through
\(\A_n/I=F[u_1,\ldots,u_n]\) and discards exactly the ideal that carries
\(\omega\). For \(\chi\) it is the image of \(D_w([[t,z],w])=-C\) modulo \(I\),
which is zero, whereas \(\omega(\chi)=-t\wedge z\) is the class of \(-C\) in
\(I/[\A_n,I]\).
\end{remark}

\section{Free Lie algebras and free metabelian groups}
\label{sec:groups}

Free Lie algebras of every finite rank, and free metabelian groups of
rank at least four, have only tame automorphisms~\cite{Cohn64,
BachmuthMochizuki85,Romankov85}. In both cases the analogue of
\(\omega\) vanishes identically. This section makes that precise and
explains why free metabelian Lie algebras behave differently.

\subsection{Free Lie algebras}
Cohn proved that every automorphism of a free Lie algebra \(L_n\) of
finite rank over a field is tame~\cite{Cohn64}. Consequently, the tame
automorphisms of \(M_n\) are exactly those induced by automorphisms of
\(L_n\); this is how Bryant and Drensky define
tameness~\cite{BryantDrensky}.

The construction of Section~\ref{sec:fox} applies to \(L_n\) itself,
with \(\A_n\) replaced by the free associative algebra
\(F\langle U_1,\ldots,U_n\rangle\); no relations are needed. It gives
Jacobians \(J_L(\psi)\in\GL_n(F\langle U_1,\ldots,U_n\rangle)\) for
\(\psi\in\Aut(L_n)\), with the same chain rule. If \(\psi\) induces
\(\bar\psi\) on \(M_n\), then \(J(\bar\psi)\) is the image of
\(J_L(\psi)\) under the quotient map onto \(\A_n\). By Gersten's
theorem~\cite{Gersten65},
\(K_1(F\langle U_1,\ldots,U_n\rangle)=K_1(F)=F^\times\). Hence the
Jacobian class of an automorphism of \(L_n\) is the class of the
determinant of its linear part: free Lie algebras admit no
\(K_1\)-obstruction to tameness, in accordance with Cohn's theorem.

The same argument shows that \(\omega\) is an obstruction to lifting. If
\(\varphi\in\IAut(M_n)\), extended by fixing additional generators, is
induced by an automorphism of some \(L_N\), then
\(\omega(\varphi)=0\) by Proposition~\ref{prop:k1-coefficient} and
Theorem~\ref{thm:omega}(iii). Thus \(\chi\), with \(\omega(\chi)\ne0\),
does not lift to any free Lie algebra of finite rank, even after
stabilization. Conversely, for \(n\geq5\), Theorem~\ref{thm:quotient}
shows that every \(\varphi\in\IAut(M_n)\) with \(\omega(\varphi)=0\)
lifts to \(L_n\). Section~\ref{sec:lifting} shows that the obstruction
already appears in the free solvable Lie algebra of derived length three.
Lifting problems for automorphisms of relatively free
algebras were studied by Bryant and Drensky~\cite{BryantDrenskyLift}. The
obstruction arises in the passage from \(F\langle U_1,\ldots,U_n\rangle\),
whose \(K_1\) is trivial, to its quotient \(\A_n\), in which the
commutators \(C_{ij}\) span a square-zero ideal whose classes survive in
\(K_1\) (Proposition~\ref{prop:k1-coefficient}).

\subsection{Free metabelian groups}
Let \(\Gamma_n\) be the free group on \(x_1,\ldots,x_n\), so that
\(\Gamma_n/\Gamma_n''\) is the free metabelian group of rank \(n\). In the integral group ring \(\mathbb Z[\Gamma_n]\), let
\(\Delta\) be the augmentation ideal and \(\mathfrak i\) the two-sided
ideal generated by the elements \(c-1\) with \(c\in \Gamma_n'\). Put
\[
 \Lambda_n=\mathbb Z[\Gamma_n]/\mathfrak i\Delta,
\]
and let \(\bar{\mathfrak i}\) be the image of \(\mathfrak i\). Then
\(\bar{\mathfrak i}^2=0\) and
\(\Lambda_n/\bar{\mathfrak i}=\mathbb Z[\Gamma_n/\Gamma_n']
=\mathbb Z[t_1^{\pm1},\ldots,t_n^{\pm1}]\), where \(t_i\) is the image of
\(x_i\).

The ring \(\Lambda_n\) plays the role of \(\A_n\): the Fox derivatives
\(\partial_i\) of \(\mathbb Z[\Gamma_n]\), normalized by
\(\partial(uv)=\partial u+u\,\partial v\), descend to \(\Gamma_n/\Gamma_n''\) with
values in \(\Lambda_n\). Indeed, for \(c,c'\in \Gamma_n'\) both
\([c,c']-1\) and
\[
 \partial_i[c,c']=(1-cc'c^{-1})\,\partial_ic
 +c\,(1-c'c^{-1}c'^{-1})\,\partial_ic'
\]
lie in \(\mathfrak i\Delta\), because \(\partial_ic\) has augmentation
zero. Moreover, the elements \(w\) with \(w-1\in\mathfrak i\Delta\) and
all \(\partial_iw\in\mathfrak i\Delta\) form a normal subgroup, which
therefore contains \(\Gamma_n''\).

\begin{proposition}
\label{prop:groups}
The natural map \(K_1(\Lambda_n,\bar{\mathfrak i})\to K_1(\Lambda_n)\)
is zero. Hence the reduction map
\[
 K_1(\Lambda_n)\longrightarrow K_1(\mathbb Z[t_1^{\pm1},\ldots,t_n^{\pm1}])
\]
is injective: the \(K_1\)-class of a Jacobian over \(\Lambda_n\) is
determined by its commutative reduction, Bachmuth's
Jacobian~\cite{Bachmuth65}.
\end{proposition}

\begin{proof}
For \(a\in\Lambda_n\) and \(c\in\bar{\mathfrak i}\) we have
\([a,c]=(a-\epsilon(a))c\), because \(\bar{\mathfrak i}\Delta=0\); thus
\([\Lambda_n,\bar{\mathfrak i}]=\Delta\bar{\mathfrak i}\). Modulo
\(\Delta\bar{\mathfrak i}\), every generator \(a(c-1)b\) of
\(\bar{\mathfrak i}\) is congruent to \(\epsilon(a)\epsilon(b)(c-1)\).
Moreover, \(c\mapsto c-1\) is a homomorphism
\(\Gamma_n'\to\bar{\mathfrak i}/\Delta\bar{\mathfrak i}\) that is invariant
under conjugation by \(\Gamma_n\), so it factors through
\(\Gamma_n'/[\Gamma_n',\Gamma_n]\), which is generated by the classes of the
commutators \([x_i,x_j]\). By Lemma~\ref{lem:square-zero-trace},
\(K_1(\Lambda_n,\bar{\mathfrak i})\cong\bar{\mathfrak i}/
\Delta\bar{\mathfrak i}\) is therefore generated by the relative classes
of the units \(x_ix_jx_i^{-1}x_j^{-1}\) of \(\Lambda_n\). These are
commutators of units, so their classes in \(K_1(\Lambda_n)\) vanish.
The second assertion follows from the exact
sequence~\eqref{eq:relative-exact}.
\end{proof}

By the fundamental theorem of algebraic \(K\)-theory for the regular
ring \(\mathbb Z\) (see~\cite[Chapter~III]{Weibel}),
\(K_1(\mathbb Z[t_1^{\pm1},\ldots,t_n^{\pm1}])\) consists of the classes
of the units \(\pm t_1^{a_1}\cdots t_n^{a_n}\). So for free metabelian
groups the \(K_1\)-class of the Jacobian is determined by its
determinant, and every value is attained by a tame automorphism: for IA
automorphisms the determinant is a monomial \(t_1^{a_1}\cdots
t_n^{a_n}\)~\cite{Bachmuth65}. Every such monomial is the determinant of a
product of the tame automorphisms \(x_i\mapsto x_jx_ix_j^{-1}\), \(i\ne j\),
since this map has determinant \(t_j\) and determinants are multiplicative on
IA automorphisms. (Inner automorphisms do not suffice when \(n\geq3\):
conjugation by \(g\) has determinant \(\bar g^{\,n-1}\), where \(\bar g\) is
the image of \(g\).) No stable \(K_1\)-obstruction to tameness exists, even
with the noncommutative coefficients \(\Lambda_n\).

The contrast with Lemma~\ref{lem:trace-injection} is the one described
in the introduction. The generators \(1+C_{ij}\) of \(K_1(\A_n,I)\) are
not commutators of units, since the variables \(U_i\) are not
invertible. In rank three, free metabelian groups do have wild
automorphisms~\cite{Chein,BachmuthMochizuki82}. By
Proposition~\ref{prop:groups} they are invisible to stable
\(K_1\)-invariants, consistent with the fact that they become tame after
adjoining one generator~\cite{BachmuthMochizuki85,Romankov85}.

\section{Lifting along the derived series}
\label{sec:lifting}

In this section \(n\geq2\) and \(F\) is arbitrary. Recall that
\(S_{n,c}=L_n/L_n^{(c)}\). Put \(\gamma_1L_n=L_n\) and
\(\gamma_{k+1}L_n=[\gamma_kL_n,L_n]\), let
\(\mathfrak n_n=L_n/\gamma_3L_n\) be the free nilpotent Lie algebra of class
two, and put
\[
 P_n=L_n/[\gamma_3L_n,\gamma_3L_n].
\]
Since \(L_n''\subseteq\gamma_4L_n\subseteq\gamma_3L_n\), we have
\(L_n^{(c)}\subseteq L_n'''\subseteq[\gamma_3L_n,\gamma_3L_n]\subseteq
L_n''\) for \(c\geq3\), and all these ideals are fully invariant, that is,
stable under every endomorphism of \(L_n\). Hence
\(P_n\) is a quotient of \(L_n\) and of every \(S_{n,c}\) with \(c\geq3\),
and \(M_n\) is a quotient of \(P_n\). If \(Q\) is the quotient of \(L_n\) by
a fully invariant ideal contained in \(L_n''\), then every automorphism of
\(Q\) preserves \(Q''\) and induces an automorphism of \(Q/Q''=M_n\); as in
the introduction, an automorphism of \(M_n\) is induced from, or lifts to,
\(Q\) if it arises in this way. An automorphism of \(M_n\) induced
from \(L_n\) or from some \(S_{n,c}\) with \(c\geq3\) is therefore induced
from \(P_n\). The automorphisms of \(M_n\) induced from a given quotient form
a subgroup.

\subsection{Jacobians of lifts}
As in Section~\ref{sec:groups}, the construction of Section~\ref{sec:fox}
applies to \(L_n\) with \(\A_n\) replaced by the free associative algebra
\(F\langle U\rangle=F\langle U_1,\ldots,U_n\rangle\), which \(\rho\)
identifies with the enveloping algebra \(U(L_n)\); the identities
\eqref{eq:fox-definition} and \eqref{eq:fundamental-fox} and the chain rule
hold with the same proofs. For \(f=(f_1,\ldots,f_n)\in L_n^n\) let
\(J_L(f)\) be the matrix over \(F\langle U\rangle\) whose \(j\)-th column is
\(D(f_j)\); thus \(J_L(\psi)=J_L(\psi(x_1),\ldots,\psi(x_n))\) for an
endomorphism \(\psi\) of \(L_n\). The Fox derivative of \(M_n\) is the image
of that of \(L_n\) under the quotient map \(F\langle U\rangle\to\A_n\). The
next lemma is the easy half of the Jacobian criterion for algebras of the
form \(L_n/[R,R]\)~\cite{Shpilrain93,Umirbaev93}.

\begin{lemma}
\label{lem:lift-jacobian}
Let \(R\) be a fully invariant ideal of \(L_n\), let \(G=L_n/R\), and let
\(\pi_G:F\langle U\rangle=U(L_n)\to U(G)\) be the induced map. If
\(f_1,\ldots,f_n\in L_n\) are such that \(x_i\mapsto f_i+[R,R]\) defines an
automorphism of \(L_n/[R,R]\), then \(\pi_G(J_L(f))\in\GL_n(U(G))\).
\end{lemma}

\begin{proof}
For \(r,s\in R\), \eqref{eq:fox-definition} gives
\(D([r,s])=D(r)\rho(s)-D(s)\rho(r)\), and
\(\pi_G\rho(r)=\pi_G\rho(s)=0\). Since \([R,R]\) is spanned by such
brackets, \(\pi_GD\) vanishes on \([R,R]\). Let \(g_1,\ldots,g_n\in L_n\)
induce the inverse automorphism, and let \(\psi,\psi'\) be the
endomorphisms of \(L_n\) with \(\psi(x_i)=f_i\) and \(\psi'(x_i)=g_i\).
They preserve \(R\), so they induce mutually inverse automorphisms of \(G\),
and hence ring automorphisms \(\widehat\psi_G,\widehat{\psi'}_G\) of
\(U(G)\) with \(\pi_G\widehat\psi=\widehat\psi_G\pi_G\) and
\(\pi_G\widehat{\psi'}=\widehat{\psi'}_G\pi_G\). Put \(Y=\pi_G(J_L(f))\)
and \(Y'=\pi_G(J_L(g))\). Since \(\psi'\psi(x_i)\) and \(\psi\psi'(x_i)\)
are congruent to \(x_i\) modulo \([R,R]\), the chain rule gives
\[
 I_n=Y'\,\widehat{\psi'}_G(Y),\qquad I_n=Y\,\widehat\psi_G(Y').
\]
Applying \(\widehat\psi_G\) to the first identity shows that
\(\widehat\psi_G(Y')\) is also a left inverse of \(Y\).
\end{proof}

\subsection{A common quotient}

\begin{lemma}
\label{lem:common-quotient}
Let \(\bar\A_n=\A_n/I\Delta\), let \(q:\A_n\to\bar\A_n\) be the quotient
map, and let \(\bar I=q(I)\).
\begin{enumerate}
\item \(\Delta\bar I=\bar I\Delta=0\), \([\bar\A_n,\bar I]=0\),
 \(\bar\A_n/\bar I\cong F[u_1,\ldots,u_n]\), and \(q\) induces an
 isomorphism \(I/[\A_n,I]\to\bar I\).
\item The composite \(F\langle U\rangle\to\A_n\to\bar\A_n\) factors through
 \(U(\mathfrak n_n)\).
\end{enumerate}
\end{lemma}

\begin{proof}
(i) By Proposition~\ref{prop:trace-quotient}, \([\A_n,I]=I\Delta\), so
\(\bar I=I/[\A_n,I]\). Since \(I\Delta\subseteq I\), we get
\(\bar\A_n/\bar I=\A_n/I\cong F[u_1,\ldots,u_n]\). The relation
\(\Delta\bar I=0\) is inherited from \(\Delta I=0\), and \(\bar I\Delta=0\)
by construction; as \(\bar\A_n=F+\Delta\), also \([\bar\A_n,\bar I]=0\).

(ii) The Lie homomorphism \(L_n\to\bar\A_n^-\), \(x_i\mapsto U_i\), maps
\(L_n'\) into \(\bar I\), which is central by (i). Hence it vanishes on
\(\gamma_3L_n=[L_n',L_n]\), and the induced algebra map
\(F\langle U\rangle=U(L_n)\to\bar\A_n\), which is the composite in
question, factors through \(U(\mathfrak n_n)\).
\end{proof}

\subsection{The obstruction}

\begin{proposition}
\label{prop:lifting}
Let \(\varphi\in\IAut(M_n)\). If \(\varphi\) is induced by an automorphism
of \(P_n\), in particular if it is induced by an automorphism of \(L_n\) or
of \(S_{n,c}\) for some \(c\geq3\), then \(\omega(\varphi)=0\).
\end{proposition}

\begin{proof}
Choose \(f_1,\ldots,f_n\in L_n\) such that
\(x_i\mapsto f_i+[\gamma_3L_n,\gamma_3L_n]\) is an automorphism of \(P_n\)
inducing \(\varphi\). By Lemma~\ref{lem:lift-jacobian} with
\(R=\gamma_3L_n\), the matrix \(Y=\pi_{\mathfrak n}(J_L(f))\) is invertible
over \(U(\mathfrak n_n)\), where \(\pi_{\mathfrak n}\) is the map
\(F\langle U\rangle\to U(\mathfrak n_n)\). The Lie algebra
\(\mathfrak n_n\) is finite-dimensional, and by the
Poincar\'e--Birkhoff--Witt theorem the graded ring associated with the
standard filtration of \(U(\mathfrak n_n)\) is a polynomial ring over
\(F\). Quillen's theorem on filtered rings~\cite[\S6, Theorem~7]{Quillen73}
therefore gives \(K_1(U(\mathfrak n_n))=K_1(F)=F^\times\), so
\([Y]=[\lambda]\) for some \(\lambda\in F^\times\).

Let \(\varpi:U(\mathfrak n_n)\to\bar\A_n\) be the map of
Lemma~\ref{lem:common-quotient}(ii). Since the Fox derivative of \(M_n\) is
the image of that of \(L_n\), we have \(\varpi(Y)=q(J(\varphi))\), and hence
\([q(J(\varphi))]=[\lambda]\) in \(K_1(\bar\A_n)\). The augmentation of
\(J(\varphi)\) is \(I_n\), so the image of \([q(J(\varphi))]\) in
\(K_1(\bar\A_n/\bar I)=K_1(F[u_1,\ldots,u_n])\cong F^\times\) is trivial
(Remark~\ref{rem:k-theory}), whereas the image of \([\lambda]\) is
\(\lambda\). Hence \(\lambda=1\) and \([q(J(\varphi))]=0\).

On the other hand, \([J(\varphi)]\) is the image of
\(\kappa(\varphi)\in K_1(\A_n,I)\), so \([q(J(\varphi))]\) is the image of
\(q_*\kappa(\varphi)\in K_1(\bar\A_n,\bar I)\). By
Lemma~\ref{lem:trace-injection}, applied to \((\bar\A_n,\bar I)\), we get
\(q_*\kappa(\varphi)=0\). By naturality of the trace
(Lemma~\ref{lem:square-zero-trace}) and
Lemma~\ref{lem:common-quotient}(i), the isomorphism
\(I/[\A_n,I]\to\bar I\) sends \(\omega(\varphi)=\tr\kappa(\varphi)\) to
\(\tr q_*\kappa(\varphi)=0\). Hence \(\omega(\varphi)=0\).
\end{proof}

\begin{proof}[Proof of Theorem~\ref{thm:lifting}]
(i) We have \(\omega(\chi)=-t\wedge z\) and \(\omega(\Phi)=t\wedge z\), as
in the proofs of Theorems~\ref{thm:chein} and~\ref{thm:lie-anick}, and
\(\omega(\xi)=-x_1\wedge x_2\), as in the proof of
Corollary~\ref{cor:exponential}(i). These values are nonzero, and by
Theorem~\ref{thm:omega}(iii) they do not change when free generators are
adjoined. Proposition~\ref{prop:lifting} therefore applies in every rank.

(ii) Let \(n\geq5\). Elementary automorphisms are given by the same formulas
in every relatively free Lie algebra, so tame automorphisms of \(M_n\) are
induced from \(S_{n,c}\). Conversely, let \(\alpha\in\Aut(M_n)\) be induced
from \(S_{n,c}\), and write \(\alpha=\eta g\) with \(g\in\GL(V)\) and
\(\eta\in\IAut(M_n)\). Then \(g\) is induced from \(S_{n,c}\), hence so is
\(\eta\), and Proposition~\ref{prop:lifting} gives \(\omega(\eta)=0\). By
Theorem~\ref{thm:quotient}, \(\omega\) induces an isomorphism
\(\IAut(M_n)/\mathcal T_n\cong\Lambda_F^2V\), so \(\eta\in\mathcal T_n\)
and \(\alpha\) is tame.
\end{proof}

\begin{remark}
\label{rem:lifting-small-rank}
By Proposition~\ref{prop:lifting} and Corollary~\ref{cor:stable-tameness},
every automorphism of \(M_n\) induced from \(S_{n,3}\) is stably tame, in
every rank. For \(n=3,4\) we do not know whether every automorphism whose
IA part has \(\omega=0\) is induced from \(S_{n,3}\). The proof of (ii)
shows that the image of \(\Aut(S_{4,c})\to\Aut(M_4)\) is \(\TAut(M_4)\)
whenever \(\ker\omega=\mathcal T_4\).
\end{remark}

\begin{remark}
\label{rem:lifting-nilpotent-by-abelian}
Over a field of characteristic zero, Kofinas and Papistas showed that if
\(W\subseteq L_n''\) is a fully invariant ideal with \(L_n'/W\) nilpotent,
then every automorphism of \(M_n\) is induced from
\(L_n/W\)~\cite[Lemma~3.1]{KofinasPapistas22}. This applies to the free
(nilpotent of class two)-by-abelian Lie algebra
\(L_n/[[L_n',L_n'],L_n']\), and to its quotient
\(R_n=L_n/([[L_n',L_n'],L_n']+[\gamma_3L_n,\gamma_3L_n])\) studied
in~\cite{KofinasPapistas22}, which is also a quotient of \(P_n\). So the
obstruction of Proposition~\ref{prop:lifting} disappears in passing from
\(P_n\) to \(R_n\). By Proposition~\ref{prop:lifting}, applied to
\(\chi\), the nilpotency hypothesis cannot be dropped: for
\(W=[\gamma_3L_n,\gamma_3L_n]\) and \(n\geq3\) the conclusion fails.
\end{remark}

\section{Use of AI}\label{sec:AI}

Anthropic's Claude model (Opus 5.5) and OpenAI's GPT-6 models were used for checking calculations and arguments, for literature searches, and for editing. The authors have verified all statements and proofs and are responsible for them, for the citations, and for the final presentation.

\microtypesetup{expansion=false}

\end{document}